\documentclass[xypic,syntonly,amssymb,verbatim,12pt]{amsart}
\usepackage{graphicx}
\usepackage[all]{xy}
\usepackage{amssymb}
\usepackage{amsmath}
\usepackage[mathscr]{euscript}

\usepackage{epsfig}

\theoremstyle{plain}
\newtheorem{Thm}{Theorem}
\newtheorem{Prop}[Thm]{Proposition}
\newtheorem{Cor}[Thm]{Corollary}
\newtheorem{Lem}[Thm]{Lemma}
\newtheorem{Def}[Thm]{Definition}

 \theoremstyle{definition}
\theoremstyle{remark}
\newtheorem{Rems} {Remark}
\newtheorem{Exams}{Example}
\numberwithin{equation}{section}

\begin{document}
 \title[Yang-Mills Connections]{Yang-Mills connections on modules\\ over associative algebras}

 \author{ ANDR\'{E}S   VI\~{N}A}
\address{Departamento de F\'{i}sica. Universidad de Oviedo.   Avda Calvo
 Sotelo.     33007 Oviedo. Spain. }
 \email{vina@uniovi.es}
%\thanks{This work has been partially supported by Ministerio de Ciencia y
%Tecnolog\'{\i}a, grant FPA2009-11061}

\begin{abstract}
Taking as model  the connections on a coherent sheaf, we define the connections on modules over an associative algebra $A$, and the connections on the objects of the derived category $D^b(\mathbf {mod}_A)$. In this setting, we show some homological properties defined from the flat connections. We define the Yang-Mills functional on the objects of $D^b(\mathbf {mod}_A)$. 
 For certain $A$-modules $M,$ we obtain results on the cardinality of the quotient set  $\{\hbox{Yang-Mills connections on M}\}/\hbox{gauge equivalence}$.
 
 \end{abstract}

 \maketitle

  % \smallskip


 %\medskip

%\centerline{}

\bigskip

\section*{Introduction}

We will briefly describe how the concept of a Yang–Mills connection on coherent sheaves can be appropriately translated to objects in a derived category of modules.
 
\subsection{Connections on Coherent Sheaves}\label{Ss01}
A connection on a coherent sheaf ${\mathscr F}$ over a complex  manifold $Y$ is a morphism of abelian sheaves $\nabla: {\mathscr F}\to\Omega^1_Y({\mathscr F}):=\Omega^1_Y\otimes_{{\mathscr O}_Y}{\mathscr F}$, 
 which satisfies the Leibniz's rule relative to the product of holomorphic functions by sections of ${\mathscr F}.$

A connection allows to ``derive'' sections of ${\mathscr F}$ along  tangent vectors to $Y.$ That is, it permits to identify the stalks of ${\mathscr F}$ at ``infinitesimally close points'' of $Y.$ Conversely, such an identification determines a connection. 

Infinitesimal proximity can be formalized via the concept of the first diagonal neighborhood $Y^{(1)}$ of $Y$  \cite[p.\,698]{G-H}.
 Let $\Delta$ be the diagonal of $Y$ and $p_1,\,p_2:\Delta \subset  Y\times Y\to Y$ the projections. Thus, one may consider a connection as a morphism between the inverse images $p_1^*({\mathscr F})\to p_2^*({\mathscr F})$  that is the identity over $Y$ \cite[p.\,6]{Deligne}.

By the adjunction relation of the functors $p_1^*\dashv p_{1*}$
$${\rm Hom}_{{\mathscr O}_{Y^{(1)}}}(p_1^*({\mathscr F}),\,p_2^*({\mathscr F}))\cong
 {\rm Hom}_{{\mathscr O}_Y}({\mathscr F},\, {\mathscr J}^1({\mathscr F})),$$
where ${\mathscr J}^1({\mathscr F}):=p_{1*}p_2^*({\mathscr F})$ is first jet sheaf of ${\mathscr F}.$

On the other hand,  one has a natural morphism $\pi:p_{1*}p_2^*({\mathscr F})\to {\mathscr F}$. Thus, one can define a  connection
 on ${\mathscr F}$ as a morphism ${\mathscr F}\to {\mathscr J}^1({\mathscr F})$ which is a  right inverse of $\pi$ in the category $\mathbf{coh}(Y),$ of coherent sheaves on $Y$.
 
  The first jet sheaf ${\mathscr J}^1({\mathscr F})$ is isomorphic to the abelian sheaf ${\mathscr F}\oplus \Omega^1_Y({\mathscr F})$ endowed with the ${\mathscr O}_Y$-module structure defined by
$$f(\sigma \oplus\beta)=f\sigma\oplus(f\beta+{\rm d}f\otimes\beta).$$
Under this isomorphism, $\pi$ corresponds to  the canonical projection
${\mathscr F}\oplus \Omega^1_Y({\mathscr F})\to {\mathscr F},$
  and a right inverse of $\pi$ defines an operator $\nabla$ which satisfies Leibniz' rule. That is, the connections on ${\mathscr F}$ are the splittings of the exact sequence, 
  \begin{equation}\label{Exact-sheaves}
0\to \Omega^1_Y({\mathscr F})\to {\mathscr J}^1({\mathscr F})
\overset{\pi}{\rightarrow}{\mathscr F}\to 0.
\end{equation}
   (For details see \cite{Vina24, Vina24b}). 

\smallskip

\subsection{Connections on Modules over $k$-Algebras}\label{Ss02}

The above approach to the definition of connection carries over to the setting of {\it commutative} $k$-algebras. The guiding idea is the contravariant  equivalence between finitely generated $A$-modules, where $A$ is an   abelian  Noetherian $k$-algebra, and coherent sheaves on the affine scheme $X={\rm Spec}\,A.$

 The multiplication map  $ \mu:a\otimes b\in A\otimes_k A\mapsto ab\in A$ corresponds in the mentioned equivalence to the diagonal embedding $ X\subset X\times X$. Let ${\sf T}:=(A\otimes_kA)/I^2,$ where $I$ is the kernel of $\mu.$ Thus, ${\sf T}$ is the correlate of the first diagonal neighborhood of $X$. On the other hand $\Omega^1_{\rm Kahler}(A)\cong I/I^2$ 
 \cite[Lemma 10.131.13]{Stacks}.

 We have the ring morphisms $i_1:a\in A\mapsto a\otimes 1+I^2\in {\sf T}$ and
$i_2:a\in A\mapsto 1\otimes a+I^2\in{\sf  T},$ and the corresponding functors between the respective categories of modules
$i_{1!}:{\bf mod}_A\leftrightarrows {\bf mod}_{\sf T}:i_2^*.$

Given an $A$-module $M,$ by the contravariant equivalence,
$J^1(M):=i_2^*i_{1!}(M)$  can be considered  first jet module of $M.$
According to the above description in the framework of coherent sheaves, we define a  connection on $M$ as  a right inverse, in the category of $A$-modules, of the natural morphism $J^1(M)\to M.$
The functor $i_2^*$   has as left adjoint functor to $i_{2!}.$ Thus, a connection on $M$ can be considered as an element
of 
 ${\rm Hom}_{\sf T}(i_{2!}(M),\,i_{1!}(M)),$ 
which restricted to $M$ is the identity.

\smallskip

 The first neighborhood of the diagonal of  $X={\rm Spec}(A)$   is 
 $X_{{\Delta}}^{(1)}={\rm Spec}({\sf T}).$ The functors  between the categories of coherent sheaves associated to the functors $i_{1!}$ and $i_2^*$ will be denoted by $\pi_{1!}:\mathbf{coh}(X^{(1)}_{\Delta})\to \mathbf{coh}(X)$  and 
 $\pi_{2}^*: \mathbf{coh}(X)\to \mathbf{coh}(X^{(1)}_{\Delta}),$ respectively.
 Denoting by $\tilde M$   the coherent sheaf  on $X$  associated to
 $M,$
  one has   the isomorphisms
  $$ {\rm Hom}_{\sf T}(i_{2!}(M),\,i_{1!}(M)) 
 \cong {\rm Hom}_{\mathbf{coh}(X^{(1)}_{\Delta})}(\pi_{1}^*(\tilde M),\,\pi_{2}^*(\tilde M).$$ 
 Hence, the connection on $M$ gives an identification between the stalks of $\tilde M$ at  ``infinitesimally close points'' (i. e., a connection on the sheaf $\tilde M$).

\smallskip

\subsection{Connections on Objects of the Derived Category}\label{Ss04} 
We will consider the case when $A$  is an associative ({\it not necessarily commutative}) $k$-algebra.
The description given in Paragraph \ref{Ss02} needs some adjustments to accommodate the new setting.
 In this case, one defines the algebra of $1$-forms $\Omega^1(A)$  as the kernel of the multiplication $\mu:T:=A\otimes_kA\to A$ \cite{Ginzburg,Loday}. This fact makes it necessary to modify the above morphisms $i_a$.
Here we consider the   ring  homomorphisms 
\begin{equation}\label{j1j2}
j_1:c\in A \to c\otimes 1_A\in T, \qquad j_2:c\in A \to 1_A\otimes c\in T
, \end{equation}
which determine the endofunctor $J^1=j_2^*j_{1!}$ of the category of finite generated right $A$-modules. 

The connections on a flat right $A$-module $M$
are defined, as in the commutative case, as the splittings $\varphi:M\to J^1(M)$ of the exact sequence of right $A$-modules
$$0\to \Omega^1(M):=M\otimes_A\Omega^1(A)\to J^1(M)\to M\to 0.$$

 The definition of curvature of a connection on coherent sheaves admits a natural translation to the connections on $A$-modules, and will denote by $K_{\varphi}\in {\rm Hom}_A(M,\,\Omega^2(M))$ the curvature de la connection $\varphi.$

\smallskip

The concept of jet module has a natural extension to objects of the bounded derived category
 $D^b(\mathbf{mod}_A).$ Denote by  ${\sf J}^1$ the endofunctor of $D^b(\mathbf{mod}_A)$  defined as the composition $j_2^*\circ Lj_{1!}.$
It is then reasonable to define a connection on $Q\in D^b(\mathbf{mod}_A)$ as a right inverse, in the derived category, of the canonical morphism ${\sf J}^1(Q)\to Q.$

If $A$ has finite global dimension, each object 
of $D^b(\mathbf{mod}_A)$
can be represented  by a bounded complex $P$ of projective right $A$-modules.
In this case, the derived jet functor ${\sf J}^1$
 is computed by applying the ``classical'' jet functor $J^1$ 
 degreewise, so that ${\sf J}^1(P)_i=J^1(P_i)$ for every degree $i.$
Consequently, a connection on the complex $P$ induces, for every degree $i,$ a well-defined morphism $\phi_i:H_i(P)\to H_i({\sf J}^1(P)).$ Furthermore,  these morphisms are connections on the   modules $H_i(P).$ That is, a connection on an object of $D^b(\mathbf{mod}_A)$ gives rise  canonically to connections on each of its homology modules.

\subsection{The Yang-Mills Functional}\label{Ss05} 
Let $V\to Y$ be a holomorphic vector bundle on the compact complex manifold $Y$. A Hermitian structure on $V$ and a K\"ahler metric on $Y$ determine 
 a norm  $\left\lVert\,\cdot\,\right\rVert$ in the space of $2$-forms on $Y$ with values in ${\rm End}(V).$
 Given a  connection  $\nabla$ on the vector bundle $V,$  the Yang-Mills functional   at $\nabla$ takes the value  $\left\lVert  K_{\nabla}\right\rVert^2,$
 where $K_{\nabla}$ denotes the curvature of $\nabla.$  
 The Yang-Mills connections
  are the critical points of the 
  functional $\nabla\mapsto \left\lVert  K_{\nabla}\right\rVert^2$.

To define a Yang–Mills functional on connections over a finitely generated  right
$A$-module $M$ is necessary to fix a bilinear $k$-valuated nondegenerate form $\langle -,-\rangle$ on the $k$-vector space ${\rm Hom}_A(M,\,\Omega^2(M)).$  The Yang-Mills connections on $M$ are the points on which the map $\varphi\mapsto\langle K_{\varphi},\, K_{\varphi}\rangle$ is stationary.

Given a connection on an object $P\in D^b(\mathbf{mod}_A)$, if on the vector spaces ${\rm Hom}_A(H_i(P),\,\Omega^2(H_i(P)))$ is defined a nondegenerate bilinear form $\langle -,-\rangle_i$, we define the value of the Yang-Mills functional at the connection on $P$ as
$$\sum_i(-1)^i\langle K_{\phi_i},\, K_{\phi_i} \rangle_i,$$
 where $\phi_i$ is the connection induced on the homology module $H_i(P)$.

%Once the functional has been defined, it is natural to investigate its stationary points. In the terminology suggested by Ginzburg, this amounts to developing Yang–Mills theory within the framework of associative geometry.

Once the functional has been defined, it is natural to study its stationary points; that is,   in the terminology suggested by Ginzburg, to develop Yang–Mills theory within the framework of associative geometry.

%Once the functional has been defined, it makes sense to study the corresponding stationary points; that is to say, the Yang-Mills fields in this context. In other words, following a suggestion by Ginzburg, to develop Yang-Mills theory in the framework of associative geometry.

\centerline {************************************}

\smallskip

The paper is organized as follows.   Section  \ref{Nocommutative}
concerns with the definition and properties of the connections on finitely generated modules over an associative $k$-algebra. In this section:
\begin{enumerate} 
\item
We prove that the corresponding ``Atiyah  
class'' is the obstruction to the existence of connections on a given $A$-module $M$. When this class vanishes the set of connections on $M$ is an affine space associated to the $k$-vector space ${\rm Hom}_A(M,\Omega^1(M)).$
\item  We show that a flat connection on $M$ determines a representation  of the Lie algebra ${\rm Der}(A)$ of derivations of $A$ in   the vector space ${\rm End}_k(M)$.
\item The second  Bianchi identity is proved. 
\item By means a flat connection $\varphi$ on $M$, we construct a complex
$\big({\rm Hom}_A(M,\,\Omega^{\bullet}(M)),\,\delta^{\bullet}\big)$, whose first cohomolgy group  is   
the space of flat infinitesimal  deformations of $\varphi$ modulo gauge transformations.
\end{enumerate}

Following the ideas presented above, in Section \ref{C-Derived-Cat} 
 we define the connections on the objects of the bounded  derived category $D^b(\mathbf{mod}_A)$ of finitely generated $A$-modules.
 
Section \ref{S:Y-M funcional} is dedicated to the Yang-Mills connections.
Some of the results proved are the following:
\begin{enumerate}
\item If $A$ is a finite dimensional $k$-algebra and $M$ is a finitely generated right $A$-module, we prove that the space ${\mathcal S}_{\rm ym}$ of Yang-Mills connections on   $M$ is  an algebraic set of the affine space ${\mathbb A}_k^m$ defined by $m$ polynomials of degree $\leq 3$, $m$ being the dimension of the $k$-vector space  ${\rm Hom}_A(M,\,\Omega^1(M))$.
\item When $m=2$ and under weak hypotheses, we prove that the cardinal of the space ${\mathcal S}_{\rm ym}$ is $\leq 27.$
\item We determine the cardinal of the quotient ${\mathcal S}_{\rm ym}/\rm{gauge \,group},$ when $M=A_A$ is the regular right module of a $2$-dimensional  algebra $A$ (see Theorem \ref{Th_S_ym}).
\item When $A$ is a semisimple ring, a connection on the object $P\in D^b(\mathbf{mod}_A)$ is Yang-Mills iff are Yang-Mills all the connections induced on the homologies $H_i(P).$
\end{enumerate}

\section{Connections on $A$-Modules}\label{Nocommutative}

We will try to translate to   the setting of modules on an algebra the definition of connection for coherent sheaves.
We therefore seek an analogue of the exact sequence (\ref{Exact-sheaves}). We begin by constructing the object corresponding to its leftmost nontrivial term.

\subsection{Noncommutative Differential Forms.}
 Let $R$ be a commutative unitary ring and $A$ be a   
associative unital    $R$-algebra. 
 If $M$ is a  
$A$-{\em bimodule} we can consider the $R$-module ${\rm Der}(A,\,M)$ of the $R$-linear derivations from $A$ to $M$. One has a functor
 between the corresponding   categories of modules
%${\rm Der}(A,\,-\,) :{}_{A^e}{\mathfrak M}
% \to {}_R{\mathfrak M},$ where $A^e:=A\otimes_RA^{\rm op}$ is the enveloping algebra of $A$. 
  ${\rm Der}(A,\,-\,) :{}_{A^e}\mathbf {Mod} 
 \to {}_R\mathbf{Mod}.$ 
 where $A^e:=A\otimes_RA^{\rm op}$ is the enveloping algebra of $A$.
 
The algebra $\Omega^1A$, of {\it noncommutative} $1$-differential forms on $A$ \cite{C-Q}  is 
 a representing object for   
 this functor; that is, an $A$-bimodule such that for any $A$-bimodule $M$, 
 \begin{equation}\label{Der(A,M)}
 {\rm Der}(A,\,M)={\rm Hom}_{A^e}(\Omega^1A,\,M),
 \end{equation}

Next, we recall a construction of $\Omega^1A$.   
Denoting  by $\otimes$ the tensor product over $R,$ on $A\otimes A$ we consider the natural  $A$-bimodule structure:
\begin{equation}\label{left-right}
(i)\;\;a\cdot(x\otimes y)=ax\otimes y,\quad (ii)\;\; (x\otimes y)\cdot a=x\otimes ya.
\end{equation}

The  multiplication  
\begin{equation}\label{mu}
\mu:A\otimes A\to A,\quad  
\mu(\sum_ia_i\otimes b_i)=\sum_ia_ib_i
\end{equation}
is a map of $A$-bimodules. Thus, one has the following exact sequence of $A$-bimodules
\begin{equation}\label{Exact_Kernel}
0\to {\rm Ker}(\mu)\to A\otimes A\to A\to 0.
\end{equation}

We will show that the first two nontrivial terms of this sequence are related to the bimodule $\Omega^1A$.

Let $\bar A:=A/R.$ We set $\psi$ for the projection map $A\otimes A\to A\otimes \bar A,$ and denote by $\psi(x,\,y)$ the image by $\psi$ of $x\otimes y\in A\otimes A.$
 If on $A\otimes \bar A$ one defines the following $A$-actions 
\begin{equation}\label{A-actions-on-Omega}
a(\psi( x,\, y))=\psi(ax,\, y),\quad  (\psi(x,\, y))a=\psi(x,\, ya)-\psi(xy,\, a),
\end{equation}
then the  $A$-bimodule  $A\otimes \bar A$ is isomorphic to $\Omega^1A$ \cite[Prop. 10.1.2]{Ginzburg}. The element $\psi(x,\, y)$ corresponds  the $1$-form usually denoted by $x{\rm d}y$.
  Endowed $A\otimes \bar A$ with this $A$-bimodule structure,   the projection map $\psi$ is a morphism of $R$-modules, but not of $A$-bimodules.

\begin{Rems}\label{R:Comm}
In the case that $A$ is a {\em commutative} $R$-algebra then ${\rm Der}(A,\,N)$ is defined for {\em any} $A$-module $N,$ and the module of K\"ahler differentials $\Omega^1_{\rm Kahler}(A)$ satisfies
${\rm Der}(A,\,N)={\rm Hom}_{A}(\Omega^1_{\rm Kahler}(A),\,N)$ \cite[p.\,384]{Eisenbud}. Furthermore,
%When $A$ is {\it commutative} the $A$-module of K\"ahler differentials $\Omega^1_{\rm{ Kahler}}(A)$ is a representing object for     the functor ${\rm Der}(A,\,- )$ defined on the category of $A$-modules \cite[p.\,384]{Eisenbud}. Moreover, 
$\Omega^1_{\rm Kahler}(A)\cong {\rm Ker}(\mu)/({\rm Ker}(\mu))^2$ \cite[Theorem 16.24]{Eisenbud}.
\end{Rems}

 The map 
\begin{equation}\label{mapxi}
\xi:A\otimes \bar A\to {\rm Ker}(\mu),\quad \psi(x,\, y)\mapsto x\otimes y-xy\otimes 1_A\end{equation}
 is an isomorphism of $A$-bimodules \cite[2.6.2 Lem.]{Loday}.  
%Under the identification ${\rm Ker}(\mu)\cong \Omega^1A$, the exact sequence (\ref{Exact_Kernel}) translates sequence (\ref{ExactI/I2}), derived in the Appendix, into the setting of associative algebras (see Remark \ref{R:Comm}).
%\smallskip
On the other hand,
 $\psi:A\otimes A\to A\otimes\bar A$
is the left inverse in the category of $R$-modules of the monomorphism
$A\otimes\bar A \overset{\xi}{\longleftrightarrow}{\rm Ker}(\mu)\hookrightarrow A\otimes A.$
Thus, one has the following splitting in the category of $R$-{modules}
\begin{equation}\label{splitting Aotimes A}
\zeta:A\otimes A\overset{\sim}{\to} A\oplus_R \Omega^1A,\quad x\otimes y\mapsto (xy,\,\psi(x,\,y)).
\end{equation}

Using the $A$-bimodule structure on $\Omega^1(A)$ given in (\ref{A-actions-on-Omega}), we define the following left and right $A$-actions on the $R$-module  $A\oplus_R \Omega^1A$ 
\begin{equation}\label{left-rightActions}
  a\cdot(z,\,\psi(x,y))=(az,\,a\psi(x,y)),\;  (z,\,\psi(x,y))\cdot a=(za,\,\psi(x,y)a+\psi(z,a)).
\end{equation}
In a more usual notation, the right action reads
 \begin{equation}\label{moreusual}
 (z,\,\alpha)\cdot a=(za,\,\alpha a+z{\rm d}a).
 \end{equation} 
  From now on, we assume that $A\oplus_R\Omega^1A$ is endowed with the structure of $A$-bimodule defined in (\ref{left-rightActions}). The corresponding $A$-bimodule will be denoted by $\big(A\oplus_{R} \Omega^1A\big)''$.  Obviously
 this bimodule is {\em not} isomorphic to $A\oplus \Omega^1A$,  the direct sum  of  $A$ and $\Omega^1A$ in the category of $A$-bimodules.
 
  It is easy to check that $\zeta$ is compatible with left and right $A$-actions. Then, we have the following proposition.
  \begin{Prop}\label{Prop:zeta}
  The map $\zeta$ is an isomorphism of $A$-bimodules between $A\otimes A$ and $\big(A\oplus_{R} \Omega^1A\big)''$.
  \end{Prop} 
  Consequently, the exact sequence (\ref{Exact_Kernel}) may be written as
  \begin{equation}\label{ExactOmegaZeta}
  0\to\Omega^1A\to \big(A\oplus_{R} \Omega^1A\big)''\to A\to 0.
  \end{equation}

 \smallskip

 Let $M$ be a right $A$-module. We set $\Omega^1(M)$ for the right $A$-module $\Omega^1(M):=M\otimes_A \Omega^1A $. 
 
  We endow  the $R$-module $M\oplus_R\Omega^1(M)$ with the following  right $A$-action
\begin{equation}\label{mbetac}
(m,\beta)\cdot c=(mc,\, \beta c+m\otimes {\rm d}c)
 \end{equation}
 The corresponding right $A$-module will be denoted $\big( M\oplus_R\Omega^1(M)\big)^{\natural}$. From  
 %(\ref{moreusual}),
 Proposition \ref{Prop:zeta},  it follows that
 \begin{equation}\label{zeta'}
 M\otimes_A(A\otimes A)\cong \big( M\oplus_R\Omega^1(M)\big)^{\natural}.
 \end{equation}

\subsection{The First Jet Module}\label{Ss:Jet} 
 The tensor product $A\otimes A$
%Denoting $T:=A\otimes A,$ it
 has a natural ring structure, induced by 
%\begin{equation}\label{astring}
\begin{equation}\label{T_ring}
(a\otimes b)\ast(a'\otimes b')=(aa')\otimes(bb').
\end{equation}
The corresponding ring will denoted by $T$.

We have the {\it ring} homomorphisms  
$$j_1:c\in A \to c\otimes 1_A\in T, \qquad j_2:c\in A \to 1_A\otimes c\in T.$$
Obviously (\ref{left-right}) read 
\begin{equation}\label{j.c.j}
c\cdot t=j_1(c)\ast t\;\; \text{and}\;\; t\cdot c=t\ast j_2(c),\;\; \text{for} \;t\;\in T.
\end{equation}  
   
  As $(a\otimes y)\ast (x\otimes b)=a\cdot(x \otimes y)\cdot b$, the ring structure on $A\otimes A$ determines and is determined by the $A$-bimodule structure. 
  
  On the other hand, the bijection  $\zeta$  induces a ring structure on $\big(A\oplus_R\Omega^1A\big)''$ that is compatible with its $A$-bimodule structure, making $\zeta$ a ring isomorphism.

 We  consider the change of ring associated to $j_1.$
 The extension of scalars induces the functor $j_{1!}$ between the corresponding categories of finitely generated right modules.
 Since,  by  \ref{j.c.j}), the balancing condition on the tensor product $M\otimes_A T$ can be expressed as
  $ma\otimes t=m\otimes at=m\otimes j_1(a)*t$, we have
 %theis given by
\begin{equation}\label{j_1!}
j_{1!}:\mathbf{mod}_A\longrightarrow \mathbf{mod}_{T},\qquad M\mapsto M\otimes_A T.
\end{equation}

One has also the restriction functor  
\begin{equation}\label{j^*_2}
j_2^*:\mathbf{mod}_{T}\longrightarrow \mathbf{mod}_A,\qquad N\mapsto N_{\downarrow A}.
 \end{equation}

\smallskip

\begin{Def} Given a right $A$-module $M,$ 
we shall denote by $J^1(M)$ the right $A$-module $j_2^*j_{1!}(M).$ It will be called {\it the first jet module} of $M.$ 
\end{Def}
  Since $j_{1!}$ is a right exact functor and $j_2^*$ is an exact functor, it turns out that 
  \begin{equation}\label{EndofunctorJ}
  J^1=j_2^*j_{1!}
  \end{equation} 
  is a right exact endofunctor of the category $\mathbf{mod}_A.$ 

%The right $A$-module $M\otimes_A\Omega^1A$ will be denoted $\Omega^1(M)$.
 From   (\ref{zeta'}) together with (\ref{j_1!}), it follows the  following isomorphisms of right $A$-modules
$$j_2^*j{_1!}(M)\cong \big(M\otimes_AT\big)_{\downarrow A}\cong
\big(M\oplus_{R}\Omega^1(M)\big)^{\natural}.$$
That is, $J^1(M)$ is isomorphic to 
   $M\oplus_{R}\Omega^1(M)$ endowed the  right $A$-module structure (\ref{mbetac}). But $J^1(M)$ is {\em not} isomorphic to the right $A$-module $M\oplus \Omega^1(M)$.

On the other hand,  the projection map 
$\pi:J^1(M)\to M$
is a morphism of right $A$-modules. 
$\pi$ may be considered as a natural transformation $\pi:J^1\Rightarrow {\rm Id}$ between the endofunctors of $\mathbf{mod}_A$ $J^1$ and the identity.  

\subsection{Defining Connections}
As $A$ is obviously a projective $A$-module,  
the sequence 
(\ref{ExactOmegaZeta})   splits in the category of left $A$-modules. Hence, the functor $M\otimes_A (\,-\,)$ 
 applied to this sequence gives rise to the following exact sequence of right $A$-modules
\begin{equation}\label{ExactMproject}
0\to\Omega^1(M)\to J^1(M)\overset{\pi}{\longrightarrow} M\to 0.
\end{equation}

\begin{Def}\label{DefConMOdul}
A connection on the   finitely generated right $A$-module $M$ is a right inverse of $\pi$ in the category $\mathbf{mod}_A.$
\end{Def}

The map $\eta: m\in M\mapsto (m,\,0)\in \big(M\oplus_R\Omega^1(M)\big)^{\natural}$ is an $R$-morphism that, according to (\ref{mbetac}), satisfies
\begin{equation}\label{etamc}
\eta(m)c=\eta(mc)+(0,\,m\otimes {\rm d}c).
\end{equation}
Given a connection $\varphi$  on $M,$ then $\pi\circ(\varphi-\eta)=0;$  that is $\nabla:=\varphi-\eta$ is an $R$-morphism   $\Omega^1(M)$-valued. Furthermore, by (\ref{etamc})
$$\nabla(mc)=\varphi(mc)-\eta(mc)=(\varphi(m)-\eta(m))c+(0,\,m\otimes{\rm d}c).$$
In other words, $\nabla:M\to\Omega^1(M)$ satisfies the Leibniz's rule \cite[p.\,11]{Karoubi}:
\begin{equation}\label{Leibniz}
\nabla(mc)=(\nabla m)c+m\otimes {\rm d}c.
\end{equation}

\subsubsection{The Atiyah Class.}
An  
%exact
 ${\rm Ext}$ sequence associated with (\ref{ExactMproject})
% (\ref{Exact-bimodul})
 reads 
\begin{align}
0 &\to{\rm Hom}_A(M,\,\Omega^1(M))\to {\rm Hom}_A(M,\,J^1(M))\to  \notag \\
 &\overset{\pi\circ (\cdot)}{\longrightarrow}{\rm Hom}_A(M,\,M)\to {\rm Ext}^1_A(M,\,\Omega^1(M))\to  \notag
 \end{align}
The image of ${\rm id}\in {\rm Hom}_A(M,\,M)$ in ${\rm Ext}^1_A(M,\,\Omega^1(M))$ is   ${\rm At}(M),$ the Atiyah class of $M.$ From the above exact sequence, it follows
the following proposition.

\begin{Prop}\label{P:Atiyah1nocom} The vanishing of ${\rm At}(M)$ is a necessary and sufficient condition for the existence of connections on the right $A$-module $M.$ 
\end{Prop}
If $M$ is projective, ${\rm Ext}^1(M,\,-\,)=0.$ So, one has the corollary.
\begin{Cor}\label{Cor: Projective_N} Any projective finitely generated right $A$-module admits connections.
 \end{Cor}

Furthermore, if $\varphi_1,\varphi_2$ are connections on $M,$ then $\pi\varphi_1=\pi\varphi_2;$ that is,  $\varphi_1-\varphi_2\in{\rm Hom}_A(M,\,\Omega^1(M)).$ Therefore one has the proposition.

\begin{Prop}\label{P:Affine1nocom} If the set of connections on $M$ is nonempty, then this set is an affine space modeled on the abelian group  ${\rm Hom}_A(M,\,\Omega^1(M)).$
\end{Prop}

\begin{Exams}
Let $Q$ be the $2$-cycle quiver
$$Q:\quad1\overset{\alpha}{\to}2\overset{\beta}{\to}1,$$
and let $A$ denote the $k$-algebra $A=kQ/\langle\alpha\beta\alpha,\,\beta\alpha\beta\rangle.$ The right $A$-modules $P_i=e_iA,$ for $i=1,2$ are projective. Therefore for $M=P_1^{\oplus m}\oplus P_2^{\oplus n}$ admits connections. 
\end{Exams} 

\begin{Rems}\label{R:Induc-Conn} Given an $n\times n$ matrix $C$ with entries in $\Omega^1A,$ it determines a connection $\nabla$ on $A^{\oplus n}$ by setting
$$\nabla(\vec b)={\rm d}\vec b+C\cdot\vec b,$$
for $\vec b\in A^{\oplus n}$ (see \cite[p.\,11] {Karoubi}).

\smallskip

On the other hand, if $M$ is a finitely generated  projective $A$-module, then there is a submodule $N$ of $A^{\oplus n}$ for some $n,$ such that $M\oplus N\cong A^{\oplus n}.$ We denote by $M\overset{j}{\to}A^{\oplus n}\overset{p}{\to}M$ the corresponding inclusion and projection morphisms.
Then each connection $\nabla$ on $A^{\oplus n}$ determines a connection on $M$
$$M\overset{j}{\longrightarrow} A^{\oplus n}\overset{\nabla}{\longrightarrow} (\Omega^1A)^{\oplus n}\overset{p_*}{\longrightarrow}\Omega^1(M).$$
\end{Rems}

\subsection{Curvature}\label{Ss:CurvatureN} 
We denote $\Omega^n(A):=A\otimes(\bar A)^{\otimes n}.$ As before, we set  $\psi(x_0,\,x_1,\,\dots ,\,x_n)$ for the image of $x_0\otimes\dots\otimes x_n\in A^{\otimes (n+1)}$ in $ \Omega^n(A).$ This image will be also denoted by $x_0\otimes\bar x_1\otimes\dots\otimes\bar x_n.$

On $\Omega^*(A)=\oplus_{n\geq 0}\Omega^n(A),$ one defines the product 
\begin{equation}\label{psipsi}\psi(x_0,\dots,x_k)\psi(x_{k+1},\dots,x_r)=\sum_{i=0}^k(-1)^{k-i}\psi(x_0,\dots,x_ix_{i+1},\dots,x_r).
\end{equation}
 $\Omega^*(A)$ with the operator ${\rm d},$ where 
\begin{equation}\label{dpsi}{\rm d}\psi(x_0,\, x_1,\,\dots,\,  x_n)=\psi(1,\,
 x_0,\,   x_1,\,\dots,\,  x_n),
 \end{equation} is a graded differential algebra \cite[p.\,253]{C-Q}.

\smallskip

Given a connection on the right $A$-module $M,$ it may be extended to a $R$-linear map $
\nabla^{(i)}:\Omega^i(M)=M\otimes_A\Omega^i(A)\to \Omega^{i+1}(M),
$
via
\begin{equation}\label{nabla_i_mN}
\nabla^{(*)}(u\cdot\alpha)=\nabla^*(u)\cdot \alpha+(-1)^iu\cdot {\rm d}\alpha,\end{equation}
assuming that $u\in\Omega^i(M)$ and $\alpha$ an element of the algebra $\Omega^*(A).$

It is easy to check that $K:=\nabla^{(1)}\circ\nabla:M\to \Omega^2(M)$ is a morphism  of the category $\mathbf {mod}_A.$ This morphism is called the {\it curvature} of connection $\nabla.$ When $K=0,$ one says that the connection $\nabla$ is {\it flat}.

 \subsubsection{The Gauge Group} \label{gauge-inv-curvatures}
   The group ${\rm Aut}_A(M)$ of automorphisms of $M$ (the group of gauge transformations) acts in a natural way
   on the space of connections on $M.$ Given $\nabla$ a connection on $M$ and $F\in{\rm Aut}_A(M)$ we set
\begin{equation}\label{gcdotvarphi} 
F\cdot\nabla:=(F\otimes {\rm id})\circ\nabla\circ F^{-1}.
\end{equation}
%with $F\in{\rm Aut}_A(M).$
$F\cdot \nabla$ is a connection, and  we say that the connections $\nabla$ and $F\cdot\nabla$ are gauge equivalent. 
%\end{Rems} 

 From (\ref{gcdotvarphi}),
  it is immediate to check that $K_{F\cdot\nabla},$ the curvature of the
  connection $F\cdot\nabla,$ satisfies 
  \begin{equation}\label{g.curvature}
  K_{F\cdot\nabla}=(F\otimes{\rm id})\circ K_{\nabla}\circ F^{-1}.
 \end{equation}

\smallskip
\subsubsection{Contraction of Forms with Derivations}
Let ${\rm Der}(A,\, A)$ denote the set of derivations of $A$ over $R$. Given $u,v\in{\rm Der}(A,\,A)$ and $a\in A$ one defines 
$$[u,\,v](a)=u(v(a))-v(u(a)).$$
It is easy to check that $[u,\,v]$ is a derivation. With this operation ${\rm Der}(A,\,A)$ is a Lie algebra. 

From (\ref{Der(A,M)}), it follows that each derivation $u$ defines
a unique element $\iota_u\in{\rm Hom}_{A^e}(\Omega^1A,\,A)$ satisfying $\iota_u\circ{\rm d}=u$. Thus, $\iota_u$ is determined by 
 $\iota_u(a_0\otimes \bar a_1)=a_0u(a_1).$

The contraction with $u$ defines a morphism 
\begin{equation}\label{contraction} 
\Omega^2A\to \Omega^1A, \quad  a_0\otimes\bar a_1\otimes \bar a_2\mapsto a_0 u(a_1)\otimes \bar a_2,
\end{equation}
which will be also denoted by $\iota_u.$
(For the sake of greater symmetry in the notation, we shall sometimes also denote the derivation $u$ by $\iota_u$). 

Let $\alpha\in\Omega^1A$ and $u,v\in{\rm Der}(A,\,A)$ derivations. A direct calculation shows that
\begin{equation}\label{IuIvdalpha}
-[\iota_u,\,\iota_v]({\rm d}\alpha)=[\iota_u,\,\iota_v]\alpha- \iota_{[u.,v]}\alpha
\end{equation}
where on the left hand side $[\iota_u,\,\iota_v]:\Omega^2A\to A$ denotes the commutator, while in the right hand side 
$[\iota_u,\,\iota_v]=u\circ \iota_v-v\circ\iota_u:\Omega^1A\to A$. 
Formula (\ref{IuIvdalpha}) is analogous to the well-known expression for the exterior derivative of a differential $1$-form in differential geometry.

Given the $1$-forms  $\alpha=a_0\otimes\bar a_1$ and $\beta=b_0\otimes\bar b_1$. Since
$$\beta\cdot\alpha=-b_0b_1\otimes\bar a_0\otimes\bar a_1+b_0\otimes\overline{b_1a_0}\otimes\bar a_1,$$
then
\begin{equation}\label{iuivbetaalpha}
[\iota_u,\,\iota_v](\beta\cdot\alpha)=\iota_v(\beta)\iota_u(\alpha)
-\iota_u(\beta)\iota_v(\alpha).
\end{equation}

\smallskip

%%%%%%%%%%%%%%%%%%%%%%%%%%%%%%%%%%%%%%%%%%%%%%%%%%%%%%%%%%%%%%

\subsubsection{Covariant Derivative}
Let $\nabla$ be a connection on the right $A$-module $M$,   $v\in{\rm Der}(A,\,A)$ and $m$ an element of $M.$ We set $\nabla_v(m):=({\rm id}
\otimes\iota_v)(\nabla(m)).$ For the sake of simplicity, we assume that $\nabla(m)=n\otimes\alpha,$  and $\nabla(n)=q\otimes \beta,$ with $n, q\in M$ and $\alpha,\beta\in \Omega^1A$.  Then, by the Leibniz's rule,
\begin{equation}\label{nabla-unabla_v}
\nabla_u((\nabla_v(m))=q\otimes\big(\iota_u(\beta)\iota_v(\alpha) \big)+n\otimes\big(\iota_u(\iota_v(\alpha))   \big).
\end{equation}

On the other hand,
\begin{equation}\label{nablauvm}\nabla_{[u,\,v]}(m)=\iota_{[u,\,v]}(n\otimes\alpha)=n\otimes \iota_{[u,v]}(\alpha).
\end{equation}

From (\ref{IuIvdalpha}), (\ref{iuivbetaalpha}), (\ref{nabla-unabla_v}) and (\ref{nablauvm}) it follows that
%\begin{equation}\label{nablaenablv-}
%\big([\nabla_u,\,\nabla_v]-\nabla_{[u,\,v]}\big)(m)=
%-q\otimes[\iota_u,\,\iota_v ](\beta\cdot\alpha)-n\otimes[\iota_u,\,%\iota_v]({\rm d}\alpha).
%\end{equation}
\begin{equation}\label{nablaenablv-B}
\big(\nabla_u\circ \nabla_v-\nabla_v\circ\nabla_u-\nabla_{[u,\,v]}\big)(m)=-q\otimes[\iota_u,\,\iota_v ](\beta\cdot\alpha)-n\otimes[\iota_u,\,\iota_v]({\rm d}\alpha).
\end{equation}

\begin{Prop}\label{P:iota-iota-K}
Let $u,v\in{\rm Der}(A,\,A)$ and $\nabla$ a connection on $M.$ The curvature $K$ of $\nabla$ satisfies
\begin{equation}\label{iotaiotaK}
-({\rm id}\otimes[\iota_u,\,\iota_v])\circ K=[\nabla_u,\,\nabla_v]-\nabla_{[u,\,v]},
\end{equation}
for all $u,v\in{\rm Der}_R(A,\,A)$.
\end{Prop}
{\it Proof.} By the definition of $K$  together with (\ref{nabla_i_mN})
$$K(m)=(\nabla^{(1)}\circ\nabla)(m)=\nabla^{(1)}(n\otimes \alpha)=q \otimes(\beta\cdot\alpha)+n\otimes {\rm d}\alpha.$$
Then the equality (\ref{iotaiotaK}) follows from (\ref{nablaenablv-B}).
This equality has been proved assuming that $\nabla(m)$ and  $\nabla(n)$ are simple forms. Since $\nabla$  both and $\iota_u$ are $R$-linear,
 these assumptions are irrelevant, and  (\ref{iotaiotaK}) holds in full generality. \qed 

\begin{Cor}\label{C:Flat}
If the connection $\nabla$ is flat, then   the map $u\in{\rm Der}(A,\,A)\mapsto \nabla_u\in{\rm End}_R(M)$ is a representation of the Lie algebra ${\rm Der}(A,\,A).$
\end{Cor}

\subsubsection{The Operator $\delta^{1}_{\nabla}$}
Given  $E\in {\rm Hom}_A(M,\,\Omega^1(M)),$ we denote by $E^{i}$ the $R$-module morphism  $\Omega^{i}(M)\to \Omega^{i+1}(M)$ naturally  determined by $E;$ that is,  $E^0=E$ and if  $u\in \Omega^*(M)$ and $\beta\in\Omega^* (A)$
 \begin{equation}\label{Eî(m}
 E^*(u\cdot\beta)= E^*(u)\cdot \beta.
 \end{equation} 
 
If $\nabla$ a connection on $M,$ by Proposition \ref{P:Affine1nocom},   $\Hat\nabla=\nabla+E$ is a connection on $M$. Condition (\ref{Eî(m}) implies that $\Hat\nabla^{(k)},$ defined according to (\ref{nabla_i_mN}), satisfies
\begin{equation}\label{Hat-nabla-(k)}
\Hat\nabla^{(k)}=\nabla^{(k)}+E^{k}.
\end{equation}
 
  Unlike in the commutative case, a connection $\nabla$ on $M$ does not induce a connection on ${\rm Hom}_A(M,\,\Omega^1(M))$, since  ${\rm Hom}_A(M,\,\Omega^1(M))$ is not an $A$-module. Nevertheless,
if $E\in {\rm Hom}_A(M,\,\Omega^1(M)),$
  we have the following $R$-morphisms defined by means of $\nabla$: 
 \begin{equation}\label{nabla1E1}
 E^1\circ\nabla,\;\nabla^{(1)}\circ E:M\to\Omega^2(M).
 \end{equation}
 We denote 
 \begin{equation}\label{Def_delta1}
 \delta^{1}_{\nabla}(E):=\nabla^{(1)}\circ E+E^1\circ \nabla;
 \end{equation} 
 That is, $\delta^1_{\nabla}(E)$ the sum of the two compositions of the solid arrows in the
following 
%square that is {\it not} commutative. 
{\it noncommutative} diagram.
  $$\xymatrix{
M\ar[d]_E  \ar[r]^\nabla \ar@{..>}[dr]|{\hbox{\scriptsize $\delta^1_{\nabla}(E)$}}   & \Omega^1(M) \ar[d]^{E^1} \\
\Omega^1(M) \ar[r]_{{\nabla}^{(1)}} & \Omega^2(M)
} $$

 One has the following proposition.
 \begin{Prop}\label{P:K_Hat_Delta}
 Let $\Hat\nabla$ denote  the connection $\nabla+E.$ Then the curvature $\Hat K$ of $\Hat\nabla$ is given by
 \begin{equation}\label{tildeK}
 \Hat K=K+\delta^{1}_{\nabla}(E)+E^1\circ E,
 \end{equation}
 $K$ being the curvature of $\nabla$.
\end{Prop}
{\it Proof.} By (\ref{Hat-nabla-(k)}),
  $\Hat K=\Hat\nabla^{(1)}\circ \Hat\nabla=K+ \nabla^{(1)}\circ E^1+E^1\circ\nabla+E^1\circ E.$ 
  \qed

\subsubsection{Flat connections}\label{Ss:Flat}
 More generally, let $B\in{\rm Hom}_A(M,\,\Omega^k(M)),$ we denote by $B'$ the map
 \begin{equation}\label{B_sup1}
  B':\Omega^1(M)\to \Omega^{k+1}(M),\quad u\otimes \alpha\mapsto B(u)\cdot\alpha.
  \end{equation}
  In the case $k=1$, $B'$ coincides with the $B^1$ introduced in (\ref{Eî(m}). 
  
   Given a connection $\nabla$ on $M$, we set
 \begin{equation}\label{deltaknabla}
 \delta^k_{\nabla} B:=\nabla^{(k)}\circ B-(-1)^kB'\circ\nabla.
 \end{equation} 
 It is straightforward to prove the following proposition.
 \begin{Prop}\label{P:delta_B}
 For any $B\in {\rm Hom}_A(M,\,\Omega^k(M))$, $\delta^k_{\nabla}B$ is $A$-linear; that is, $\delta_{\nabla}^kB\in {\rm Hom}_A(M,\,\Omega^{k+1}(M)).$
 \end{Prop}

 \begin{Prop}(Bianchi identity)\label{Prop:Bianchi}
 Let  $\nabla $ be a connection on $M$. Then $\delta^2_{\nabla}(K_{\nabla})=0.$
 \end{Prop}
 {\it Proof.}
 If we  take $B:=K_{\nabla}\in {\rm Hom}_A(M,\,\Omega^2(M))$,  then 
 $B'$ and $\delta^2_{\nabla}(B)=\nabla^{(2)}\circ B-B'\circ \nabla$ are elements of ${\rm Hom}_A(\Omega^1(M),\,\Omega^3(M)).$
 
 Let $m\in M$ and assume that $\nabla(m)=n\otimes \alpha\in \Omega^1(M).$
 Then 
 $$B(m)=K_{\nabla}(m)=\nabla^{(1)}(n\otimes\alpha)=\nabla(n)\cdot\alpha+n\otimes{\rm d}\alpha,$$
 As ${\rm d}^2=0$,
 $$\nabla^{(2)}(B(m))=\nabla^{(1)}(\nabla(n))\cdot\alpha-\nabla(n)\cdot {\rm d}\alpha+\nabla(n)\cdot{\rm d}\alpha=K_{\nabla}(n)\cdot\alpha.$$

 On the other hand, by (\ref{B_sup1}), $B'(\nabla(m))=B'(n\otimes\alpha)=B(n)\cdot\alpha=K_{\nabla}(n)\cdot\alpha.$ Thus $\delta^2_{\nabla}(K_{\nabla})(m)=0.$ From  the $R$-linearity of the involved operators, it follows $\delta^2_{\nabla}(K_{\nabla})=0$.   \qed

 \begin{Thm}\label{P:Complex_delta}
 If $\nabla$ is a flat connection, then 
 \begin{equation}\label{complex-delta}
 \big({\rm Hom}_A(M,\,\Omega^{\bullet}(M)),\,\delta^{\bullet}_{\nabla}\big)
 \end{equation}
 is a complex of $R$-modules.
 \end{Thm}

{\it Proof.} We will prove that  $\delta^{k+1}\circ\delta^k=0.$
 Let $B\in{\rm Hom}_A(M,\,\Omega^k(M)).$ Then $\delta^k(B)=\nabla^{k}\circ B-(-1)^k B'\circ \nabla,$ where  $B':\Omega^1(M)\to \Omega^{k+1}(M)$ is defined in (\ref{B_sup1}).  Setting $E:=\delta^k(B),$ then
$$(\delta^{k+1}\circ\delta^k)(B)=\nabla^{(k+1)}\circ E-(-1)^{k+1}E'\circ \nabla.$$ 

As $\nabla$ is flat then
$$(-1)^{k+1}(\delta^{k+1}\circ\delta^k)(B)=\nabla^{(k+1)}\circ B'\circ\nabla
-\big(  \nabla^{(k)}\circ B-(-1)^k B'\circ\nabla\big)'\circ\nabla$$

Given $m\in M$ and assumed that $\nabla(m)=n\otimes \alpha$ with $n\in M$ and $\alpha\in\Omega^1(A),$ then from (\ref{nabla_i_mN}) together with (\ref{B_sup1}) it follows
\begin{align} 
&(-1)^{k+1}((\delta^{k+1}\delta^k)(B))(m)=\nabla^{(k+1)}(B(n)\cdot\alpha)- \notag \\
&-\big(   \nabla^{(k)}(B(n))-(-1)^kB'\nabla(n)\big)\cdot\alpha = 
(-1)^k(B(n)\cdot{\rm d}\alpha+B'(\nabla(n))\cdot\alpha) \notag
\end{align}
Since $\nabla$ is flat
$$0=\nabla^{(1)}\nabla(m)=\nabla^{(1)}(n\otimes\alpha)=\nabla(n)\cdot\alpha+n\otimes{\rm d}\alpha.$$
 Thus,
$B'(\nabla(n))\cdot\alpha=-B'(n\otimes{\rm d}\alpha) =-B(n)\cdot {\rm d}\alpha.$ Hence, $(\delta^{k+1}\circ\delta^k)(B)=0,$ for all $B\in{\rm Hom}_A(M,\,\Omega^k(M)).$               \qed

\smallskip

Let us assume that $R=k$ is a commutative field.
A deformation of the flat connection $\nabla$ over $k[\epsilon]/{\epsilon}^2$ is a family of  
connections on $M$ of the form $\nabla_{\epsilon}=\nabla+\epsilon E,$ with $E\in {\rm Hom}_A(M,\,\Omega^1(M)).$ By (\ref{tildeK}) the curvature $K_{\nabla_{\epsilon}}=\epsilon \delta^{(1)}_{\nabla}(E)+\epsilon^2E^1\circ E.$ Hence, if the deformation is given by a family of flat connections 
then  $\delta^{(1)}_{\nabla}(E)=0.$ 
That is, $E$ must be a $1$-cocycle in the complex 
(\ref{complex-delta}).

A infinitesimal deformation of ${\rm id}\in{\rm Aut}_A(M)$ is of the form
${\rm id}+\epsilon h,$ where $h\in{\rm End}_A(M)$. From (\ref{gcdotvarphi}) one deduces  the corresponding deformation of $\nabla$ produced by this gauge transformation: $\nabla_{\epsilon}=\nabla+\epsilon((h\otimes {\rm id})\circ \nabla-\nabla\circ h).$ The coefficient of $\epsilon$ is just $-\delta^0_{\nabla}(h).$ Thus,
two first deformations of $\nabla$ are gauge equivalent if their difference is a coboundary $\delta^0_{\nabla}(h)$ with $h\in{\rm End}_A(M).$ Therefore, one has the following proposition.
\begin{Prop}\label{DeP:formation}
Assumed that the ring $R$ is a  field $k$. Let $\nabla$ be a flat connection on $M,$ then the space of flat infinitesimal  deformations of $\nabla,$ modulo gauge transformations,  is the  first cohomology group
$H^1({\rm Hom}_A(M,\,\Omega^{\bullet}(M))).$ 
\end{Prop}

%%%%%%%%%%%%%%%%%%%%%%%%%%%%%%%%%%%%%%%%%%%%%%%%%%%%%%%%%%%%%%%

\section{Connections in the Derived Category $D^b(\mathbf{mod}_A)$}\label{C-Derived-Cat}

From now on in this section,  we assume that $A$ is a Noetherian $k$-algebra with   {\it finite global dimension}.  Then we can identify the objects  of
 the bounded derived category ${ D}^b(\mathbf{mod}_A)$ with bounded complexes  of finite generated projective right $A$-modules.
 %with bounded cohomology.
% Let us assume that $A$ is a finite-dimensional $k$-algebra and that it has finite global dimension. 
 Thus, given a bounded complex of $A$-modules, there is a bounded complex $P=(P_{\bullet},\,\partial_{\bullet})$ consisting of projective finitely generated $A$-modules isomorphic in ${ D}^b( \bold{mod}_A)$   to the first one.
 
 On the other hand, the functors $j_{1!}$ and $j^*_2$ defined in (\ref{j_1!}) and (\ref{j^*_2}) have the following properties:
 \begin{enumerate}
 \item $j^*_2$ is exact.
 \item As $j_{1!}\dashv j^*_1,$
 % $j_{1!}$ is left adjoint to $j^*_1,$
  so $j_{1!}$  is right exact.
 \item $j_{1!}$ maps $A$ into $T$ and preserves direct sums; thus, it transforms direct summands of free modules in direct summands of free modules, i.e. projective right $A$-modules in projective  right $T$-modules. 
\end{enumerate}
 To extend the functor (\ref{EndofunctorJ}), we define
 \begin{equation}\label{sfJ1}
 {\sf J}^1:=j^*_2\circ Lj_{1!}:D^b(\mathbf{mod}_A)\to D^b(\mathbf{mod}_A).
 \end{equation}
 As the family of projective objects is adapted to any right exact functor,  $Lj_!(P)$ is represented  by the complex $(j_!(P_{i}))$. Thus,
 ${\sf J}^1(P)=(j^*j_1(P_i))=(J^1(P_i)).$
%applies the complex 
%%$P_{\bullet}$ 
%$P$
% to $j^*_2(j_{1!}(P_{\bullet}))={\sf J}^1(P_{\bullet}).$
That is,  
$${\sf J}^1(P_{\bullet})=\big(P_{\bullet}\oplus\Omega^1(P_{\bullet}),\,\delta_{\bullet}\big),$$ where $\delta_{\bullet}=\partial_{\bullet}\oplus ({\rm id}\otimes\partial_{\bullet}).$ According to  (\ref{mbetac}), 
  % (\ref{J(M).c}),
  %together with Proposition is the \ref{P:Final_Isom},
   the right $A$-module structure on ${\sf J}^1(P_{\bullet})$ is given by
$$\big(\sigma_{\bullet}\,,\,\alpha_{\bullet}\big)a=(\sigma_{\bullet}a\,,\,\alpha_{\bullet}a+ \sigma_{\bullet}\otimes {\rm d}a).$$
It is straightforward to check that the operator $\delta$ is compatible with this right $A$-module structure.

%%%%%%%%%%%%%%%%%%%%%%%%%%%%%%%%%%%%%%%%%%%%%%%%%%%%%%%%%%%%%%%%%%%
%%%%%%%%%%%%%%%%%%%%%%%%%%%%%%%%%%%%%%%%%%%%%%%%%%%%%%%%%%%%%%%%%%%%%%

From (\ref{ExactMproject}), it follows that the following sequence of complexes of right $A$-modules  
\begin{equation}\label{Exact0toO}
0\to\Omega^1(P_{\bullet})\to {\sf J}^1(P_{\bullet})\overset{\pi_{\bullet}}{\rightarrow} P_{\bullet}\to 0
\end{equation}
is exact.

\begin{Def}\label{D:Con2}
 A connection on the object $P_{\bullet}$ of ${ D}^b( \bold{mod}_A)$ 
 is a right inverse of $\pi_{\bullet}$ in the category 
${ D}^b( \bold{mod}_A).$  
%\cong {\mathcal K}^b( \bold{proj}_A).$
\end{Def}

%The family of $\pi_{\bullet},$ varying the objects $P_{\bullet},$ define a natural transformation between the functors ${\sf J}^1$ and ${\rm Id}:D^b(\mathbf{mod}_A)\to D^b(\mathbf{mod}_A).$

%\smallskip

 The sequence (\ref{Exact0toO}), in turn, gives rise to the distinguished triangle
$$\Omega^1(P_{\bullet})\to {\sf J}^1(P_{\bullet})\to P_{\bullet}\overset{+1}{\rightarrow}$$
in ${ D}^b(\mathbf{mod}_A).$
From this, one derives the following Ext sequence 
\begin{align}
0&\to{\rm Hom}_{{ D}^b( \bold{mod}_A)}\big(P_{\bullet},\,\Omega^1(P_{\bullet})\big)\to {\rm Hom}_{{ D}^b( \bold{mod}_A)}\big(P_{\bullet},\,{\sf J}^1(P_{\bullet})\big)\to  \\ \notag
&\to{\rm Hom}_{{ D}^b( \bold{mod}_A)}\big(P_{\bullet},\,P_{\bullet}\big) \to {\rm Ext}^1\big(P_{\bullet},\,\Omega^1(P_{\bullet})\big)\to  \notag
\end{align}

The second nontrivial map in the above sequence is $\pi_{\bullet}\circ ,$ the composition with the projection. 
 % the complex  $\Omega^1(P_{\bullet})$ is acyclic.
  Therefore, the obstruction to the existence of  connections on $P_{\bullet}$ is the image in 
    ${\rm Ext}^1\big(P_{\bullet},\,\Omega^1(P_{\bullet})\big)$ of   ${\rm id}\in {\rm Hom}_{{ D}^b( \bold{mod}_A)}\big(P_{\bullet},\,P_{\bullet}\big).$

 Furthermore, if $\pi_{\bullet}\circ\varphi_{1\bullet}=
  \pi_{\bullet}\circ\varphi_{2\bullet},$ then 
 $$\varphi_{1\bullet}-\varphi_{2\bullet}\in {\rm Hom}_{{ D}^b( \bold{mod}_A)}\big(P_{\bullet},\,\Omega^1(P_{\bullet})\big).$$
That is, we have the proposition. 
 
 \begin{Prop}\label{P:Atiyah3} If the set of connections on 
  $P_{\bullet}\in D^b(\mathbf{mod}_A)$ 
  is nonempty, then it is     an affine space modeled on the vector space 
 $${\rm Hom}_{{ D}^b( \bold{mod}_A)}\big(P_{\bullet},\,\Omega^1(P_{\bullet})\big).$$
 \end{Prop}

 As a connection $\varphi_{\bullet}$ 
 is a morphism 
 of the derived category, it determines a well-defined morphism between the homologies 
$\phi_i: H_i(P_{\bullet})\to H_i({\sf J}^1(P_{\bullet})).$ Since $\pi_{\bullet}\circ\varphi_{\bullet}={\rm id},$ $\phi_i$   is a right inverse of $\check{\pi}_i:H_i({\sf J}^1(P_{\bullet}))\to H_i(P_{\bullet}),$ with $\check \pi_i$ the morphism induced by $\pi_{\bullet}$ on the corresponding  homologies.

As $\Omega^1A=A\otimes_k\bar A$ is a  free left $A$-module, 
then    
 $H_i(\Omega^1(P_{\bullet}))\cong  \Omega^1{A}  \otimes_A H_i(P_{\bullet}) .$ Obviously, $ H_i({\sf J}^1(P_{\bullet}))\cong H_i(P_{\bullet})\oplus H_i(\Omega^1(P_{\bullet})).$ Therefore, according to Definition \ref{DefConMOdul},
  $\phi_i$ is a connection on $H_i(P_{\bullet}).$ That is.
 \begin{Prop}\label{connections_i}
 If $A$ is a Noetherian 
  $k$-algebra with finite global dimension,
   then the connection $\varphi$ on $P_{\bullet}$ determines connections on the $A$-modules $H_i(P_{\bullet}).$
 \end{Prop}

\section{The Yang-Mills  Functional}\label{S:Y-M funcional}

\subsection{Yang-Mills on $A$-modules}\label{ssAmodules}
To motivate the extension of the Yang-Mills theory to  $A$-modules,     we briefly recall its formulation 
%for abelian groups.
 in the setting of coherent sheaves.

%we consider first this theory on coherent sheaves briefly.
%%%%%%%%%%%%%%%%%%%%%%%%%%%%%%%%%%%%%%%%%%%%%%%%%%%%%%%%%%%%%%%%%%%%%%%%%%%%%%%%%%%%%%%%%%%%%%%%%%%%%%%%%%%%%%%%%%%%%%%%%%%%%%%%%%%%%%%%%%%%%%%%%%%%%%%%%%%
\subsubsection{On Coherent Sheaves}\label{ss:Coherent} We revise the ingredients involved  in the definition of the Yang-Mills functional for connections on a coherent sheaf ${\mathscr F}$ on a K\"ahler manifold $Y$ (for more details see \cite{Vina24b}).

  The K\"ahler metric on $Y$  defines a Hermitian structure 
	 on the locally free sheaf $\Omega^k$ of holomorphic $k$-forms on $Y$.
	 Assumed that ${\mathscr F}$ is endowed with a Hermitian metric,
	then 
	  we have a Hermitian metric on the sheaf $\Omega^k\otimes_{{\mathscr O}_Y}{\mathscr End}({\mathscr F}),$  which will  denoted
%$\langle\, ,\,\rangle$.
$(\,,\,).$

For each $x\in Y$ such that ${\mathscr F}_x $ is free, by the coherence of ${\mathscr F},$ we have   natural isomorphisms
	\begin{equation}\label{dobleCong}
	\big({\mathscr Hom}_{{\mathscr O}_Y}({\mathscr F},\, \Omega^k({\mathscr F}))\big)_x \cong
	{\rm Hom}_{{\mathscr O}_x}\big({\mathscr F}_x,\, 
	\Omega^k_x\otimes_{{\mathscr O}_x} {\mathscr F}_x \big)  \cong
	\Omega^k_x\otimes_{{\mathscr O}_x}{\rm End}_{{\mathscr O}_x}({\mathscr F}_x).
	\end{equation}
	 
	 Via the canonical isomorphisms (\ref{dobleCong}), the  above Hermitian products define another one %sesquilineat form   
	$(\,,\,)_x$ on the space $\big({\mathscr Hom}_{{\mathscr O}_Y}({\mathscr F},\, \Omega^k({\mathscr F}))\big)_x.$ This is valid any $x$ in the smooth locus of ${\mathscr F}.$
	
	Given a holomorphic connection $\nabla$ on ${\mathscr F},$  its curvature $K_{\nabla}$ is an element of $\Gamma(Y,\, {\mathscr Hom}_{{\mathscr O}_Y}({\mathscr F},\, \Omega^2({\mathscr F}))$. Assumed that ${\mathscr F}$ is reflexive, then $K_{\nabla}$ is determined by its restriction to the smooth locus of ${\mathscr F}.$ By means of integration with the volume form on $Y,$ determined by the metric on $Y,$ one defines %the Yang-Mills functional by means of 
	the following inner product $\langle\,,\,\rangle$ on the complex vector space ${\rm Hom}_{{\mathscr O}_Y}({\mathscr F},\,\Omega^2({\mathscr F}))$
	$$\langle K,\,\Hat K\rangle:=\int_Y ( K ,\,\Hat K )\,{\rm d}{\rm vol}.$$
	The corresponding Yang-Mills functional associated to that set of data is the map
	$\nabla\mapsto \langle K_{\nabla},\,K_{\nabla}\rangle.$
	%\left\|K_{\nabla}\right\|^2 =
	%\int_X\langle K_{\nabla},\,K_{\nabla}\rangle\,{\rm d}{\rm vol}.$$

\subsubsection{On $A$-modules}

Let $A$ be a finite dimensional unital $k$-algebra,  $k$ being
a 
%an algebraically closed field,
commutative field, and
$M$  a finitely generated 
%projective 
right
 $A$-module. 
 Given a connection $\nabla$ on    $M$,   its curvature $K_{\nabla}\in {\rm Hom}_A(M,\,\Omega^2(M)).$ This is a finite dimensional $k$-vector space.
 
One might be tempted to translate (\ref{dobleCong}) into the context of $A$-modules as  ${\rm Hom}_A(M,\,\Omega^2(M))\cong{\rm End}_A(M)\otimes_k\Omega^2A$; however, this isomorphism of vector spaces does not hold (the left side term depends for its definition on the right $A$-module structure of $\Omega^2A$, but in the right one this structure is irrelevant).

 Attempting to mimic the situation described in subsection \ref{ss:Coherent}, we need to fix a
 $k$-bilinear $k$-valuated nondegenerate form $\langle -,-\rangle$ on  
 the $k$-vector space ${\rm Hom}_A(M,\,\Omega^2(M))$. In the following remark, we illustrate how such a form can be defined in a particular case.

\smallskip

%%%%%%%%%%%%%%%%%%%%%%%%%%%%%%%%%%%%%%%%%%%%%%%%%%%%%%%%%%%%%%%%%%%%%%%%%
\begin{Rems}{\it A form  $\langle -,-\rangle$ when $A$ is semisimple.}
If $B$ is the matrix algebra ${\sf M}_r(k)$, then the map
$$\mu:\bar X\in B/k\to {\mathcal Z}:=\mathfrak{sl}_r(k),\quad \mu(\bar X)=X-(1/r){\rm tr}(X){I}_r,$$
is a well-defined  isomorphism of $k$-vector spaces.

 Let us denote by $(\,.\,,\,.\,)$ the nondegenerate bilinear form on $B$,  %={\sf M}_r(k)$,
$\,(X,\,Y)={\rm tr}(XY),$ and we set  $(\,.\,,\,.\,)_{|{\mathcal{Z}}}$ for its restriction to ${\mathcal Z}.$ 
The radical of $(\,.\,,\,.\,)_{|{\mathcal{Z}}}$ is  $\mathcal{Z}\cap\mathcal{Z}^{\perp}$, where $\mathcal{Z}^{\perp}=kI_r.$ Hence, we have the following Lemma.

\begin{Lem} \label{Lem:()A} 
If the characteristic of $k$ is $0$, then $(\,-\,,\,-
\,)_{\bar B}$ defined by
\begin{equation}\label{bilinael_barA}(\bar X,\,\bar Y)_{\bar B}=
{\rm tr}(\mu(\bar X)\cdot \mu(\bar Y)),
\end{equation}
 is a nondegenerate the bilinear form on the $k$-vector space $\bar B:=B/k$.
\end{Lem}

Now let  $A$ denote a semisimple $k$-algebra, by the Wedderburn-Artin  theorem 
\begin{equation}\label{Wedderburn}
A\cong\prod_i{\sf M}_{n_i}(D_i),
\end{equation}
where the $D_i$ are division algebras over $k$. We assume that  $k$ is algebraically closed, then $D_i\cong k$  \cite[Prop.\,5.4.5]{Cohn}. The nondegenerate bilinear forms 
$(X,\,Y)\mapsto{\rm tr}(XY)$ on each of the simple components $B_i:={\sf M}_{n_i}(k)$ of (\ref{Wedderburn})   determine a nondegenerate symmetric bilinear $k$-valuated form (the direct sum form) on $A$. 

By the lemma, if the characteristic of k is zero, the bilinear form on $B_i$ also induces a nondegenerate bilinear form on $\bar B_i$.
Thus, we have a nondegenerate bilinear form on $\bar A$.
 The tensor product of these forms gives rise a nondegenerate symmetric bilinear   form on $\bar A\otimes \bar A$.

By the hypotheses on $M$ and $A$, $M$ is a finite dimensional $k$-vector space. Furthermore, $\Omega^2(M)=M\otimes_A(A \otimes (\bar A)^{\otimes 2})=M\otimes (\bar A)^{\otimes 2}.$ Hence,
$$\operatorname{Hom}_A(M,\,\Omega^2(M))\subset
\operatorname{Hom}_k(M,\, M\otimes (\bar A)^{\otimes 2} )\cong
\operatorname{End}_k(M)\otimes (\bar A)^{\otimes 2}.$$

On the other hand, a bilinear form  on the $k$-vector space $M$ induces a form  $\langle\,-\,,\,-\,\rangle_{\rm End}$ on ${\rm End}_k(M)$. 
The product of $\langle\,-\,,\,-\,\rangle_{\rm End}$ by the form constructed on $\bar A\otimes\bar A$ determines a  bilinear form $\langle\,-\,,\,-\,\rangle$ on 
${\rm Hom}_A(M,\,\Omega^2(M)).$

\end{Rems}

%%%%%%%%%%%%%%%%%%%%%%%%%%%%%%%%%%%%%%%%%%%%%%%%%%%%%%%%%%%%%%%%%%%%%%
We return to the general case, $A$ being a finite dimensional $k$-algebra and $M$ a finitely generated projective
  $A$-module. We add the assumption that $M$ is projective  in order to ensure, in accordance with Corollary \ref{Cor: Projective_N}, that the set ${\mathcal C}$ of connections on $M$ is nonempty. 
  By definition, the value of the Yang-Mills functional, 
  associated to $\langle -,-\rangle,$
 on the connection $\nabla$ is  
${\sf YM}(\nabla)=\langle K_{\nabla},\,K_{\nabla}\rangle.$ 
  The {\it Yang-Mills connections} are 
the critical points of the
 functional ${\sf YM}:{\mathcal C}\to k.$
 
 Given a connection $\nabla$ on $M$, by Proposition \ref{P:Affine1nocom}, a ``variation'' of $\nabla$ is of the form $\nabla_t=\nabla+tE,$ with $E\in{\rm Hom}_A(M,\,\Omega^1(M))$ and $t\in k$. From Proposition \ref{P:K_Hat_Delta}, it follows
 $$\frac{d}{dt}\Big|_{t=0}\langle K_{{\nabla}_t},\,K_{{\nabla}_t}\rangle=
 \langle K_{\nabla},\,\delta^1_{\nabla}(E)\rangle + \langle \delta^1_{\nabla}(E),\,K_{\nabla}\rangle.$$
 Thus, $\nabla$ is a Yang-Mills connection if
 \begin{equation}\label{EqYMGeneral}
 \langle K_{\nabla},\,\delta^1_{\nabla}(E)\rangle + \langle \delta^1_{\nabla}(E),\,K_{\nabla}\rangle,
 \end{equation}
 for all $E\in{\rm Hom}_A(M,\,\Omega^1(M)).$
 
 \smallskip
 
 An affine frame for the affine space ${\mathcal C}$ is defined by fixing a connection $\nabla$ and a basis of the $k$-vector space  ${\rm Hom}_A(M,\,\Omega^1(M))$. As a consequence of our hypotheses,  this space is finite-dimensional. 
 So any element  $\Hat\nabla$ of ${\mathcal C}$ can be expressed as   
 $\Hat\nabla=\nabla+\sum_ix_iE_i$ with $x_i\in k,$ where  $E_1,\dots, E_m$ is a fixed $k$-basis of ${\rm Hom}_A(M,\,\Omega^1(M))$. 
 Thus, we can consider $x_1,\dots,x_m$ the coordinates of $\Hat\nabla$ in the fixed affine frame of ${\mathcal C}$.
A change of the origin implies a translation $(x_i)\mapsto (x_i+c_i),$ where the $c_i$ are the coordinates of $\nabla$ with respect the new origin.

By (\ref{tildeK})   curvature of $\Hat\nabla$ can we be written as  
\begin{equation}\label{Knabla}
K_{\Hat\nabla}=K_{\nabla}+\sum_ix_i\delta^1_{\nabla}(E_i)+\sum_{i,j}x_ix_j(E_i^1\circ E_j).
\end{equation}
Thus, $\langle K_{\Hat\nabla},\,K_{\Hat\nabla}\rangle$ is a polynomial $P$ of degree $\leq 4$ in the $x_i$'s,
\begin{equation}\label{Pri}
P(x_i)=\langle K_{\nabla},\, K_{\nabla}\rangle+\sum_ix_i\big(\langle K_{\nabla},\, \delta^1_{\nabla}(E_i)\rangle+\langle\delta^1_{\nabla}(E_i),\,K_{\nabla}\rangle  \big)+\dots...
\end{equation}
The polynomial $P$ is the expression of the functional ${\sf YM}$ in the fixed affine frame.

 Therefore, $\nabla$ is a Yang-Mills connection if
\begin{equation}\label{partialQri}
\frac{\partial P}{\partial x_i}=0,\quad i=1,\dots, m.
\end{equation}

From (\ref{partialQri}), it follows  the   proposition.
\begin{Prop}\label{P:Variety}
Let $A$ be a finite dimensional $k$-algebra and $M$ a finitely generated projective right $A$-module. 
Then  the set of Yang-Mills connections on $M,$   is in bijective correspondence with the points of an algebraic set $\mathcal{S}_{ym}$ of ${\mathbb A}^m_k$ defined by $m$ polynomials of degree $\leq 3,$ where $m$ is 
${\rm dim}_k\,{\rm Hom}_A(M,\,\Omega^1(M)).$
\end{Prop}

\begin{Rems} \label{R:variety1} The   
algebraic variety of the Proposition \ref{P:Variety} has been constructed from a $k$-basis $\{E_1,\dots, E_m\}$ of ${\rm Hom}_A(M,\,\Omega^1(M)).$ If we consider another basis $\{F_1,\dots, F_m\},$ one has the base change matrix $N_{ia}$, 
 with $E_i=\sum_aN_{ia}F_a.$ On the other hand,
$$\delta^1_{\nabla}(E_i)=\sum_aN_{ia}\delta^1_{\nabla}(F_a)\;\; \text{and}\;\; E^1_i\circ E_j =\sum_{a,b}N_{ia}N_{jb}F_a^1\circ F_b.$$
Expressing $\Hat\nabla=\nabla+\sum_ax'_aF_a,$  then
$\langle K_{\Hat\nabla},\,K_{\Hat\nabla}\rangle$ is the following polynomial
$$Q(x'_a)= \langle K_{\nabla},\, K_{ \nabla}\rangle+\sum_ax'_a\big(\langle K_{\nabla},\, \delta^1_{\nabla}(F_a)\rangle+ \langle\delta^1_{\nabla}(F_a),\,K_{\nabla}   \rangle  \big)+\dots..$$
Hence, the polynomials $P$ and $Q$ are identical  if $x'_a=\sum_ix_iN_{ia}.$ That is, the linear transformation $(x_i)\in k^m\mapsto (x'_a)\in k^m$ gives an isomorphism between the subvarieties defined, in Proposition \ref{P:Variety},  by the bases $\{E_i\}$ and $\{F_a\}.$ 

\end{Rems}

%%%%%%%%%%%%%%%%%%%%%%%%%%%%%%%%%%%%%%%%%%%%%%%%%%%%%%%%%%%%%%%%%%%%%

\begin{Rems}\label{Flat-YM}
Since 
\begin{equation}\label{Flat-YM.Eq}\frac{\partial}{\partial x_i}\langle K_{\Hat\nabla},\,K_{\Hat\nabla}\rangle=\langle \frac{\partial}{\partial x_i} K_{\Hat\nabla},\, K_{\Hat\nabla}\rangle + \langle K_{\Hat\nabla},\, \frac{\partial}{\partial x_i} K_{\Hat\nabla}\rangle, 
\end{equation}
every flat connection is Yang-Mills.
\end{Rems}
 
\begin{Prop}\label{Th:TangentModuli}
 Let $\nabla$ be a flat connection on $M$ and $\{E_1,\dots,E_m\}$ a $k$-basis of ${\rm Hom}_A(M,\,\Omega^1(M)).$ If the characteristic of $k$ is $0$, then  the dimension of  the  tangent space of $\mathcal{S}_{ym}$ at $\nabla,$ is 
$m-r,$ where
$r$ is the rank of the matrix $(D_{ij})$, where
$$ D_{ij}=\langle\delta^1_{\nabla}(E_i),\, \delta^1_{\nabla}(E_j) \rangle +\langle\delta^1_{\nabla}(E_j),\, \delta^1_{\nabla}(E_i) \rangle .$$
 \end{Prop}
 
 {\it Proof.}
 Any   connection on $M$ can be expressed $ \Hat\nabla=\nabla+\sum_ix_iE_i,$ with $x_i\in k.$ As above, we denote by $P(x_i)$ the polynomial 
 $P(x_i)=\langle K_{\Hat\nabla},\,K_{\Hat\nabla}\rangle.$ 
 
To obtain the Hessian matrix of the polynomial function $P$ at the point $(0,\dots,0)$ (that corresponds to the connection $\nabla$) it is sufficient to determine the quadratic monomials of $P$.   
 By (\ref{Knabla}) and considering that $K_{\nabla}=0,$ it is easy to check that these quadratic terms are
 $\sum_{i,j} x_ix_jD_{ij}.$ Thus, the Hessian matrix of $P$ at $(0,\dots,0)$ is $D$. Then the proposition follows.
 \qed.

 \smallskip

The rank of the matrix $(\langle \delta^1_{\nabla}(E_i),\,\delta^1_{\nabla}(E_j)\rangle)$
is independent of the basis $E_i.$ It is in fact the rank of the bilineal form $(\delta^1_{\nabla})^*\langle -,\,-\rangle,$  induced by $\langle -,\,-\rangle$ on   the $k$-vector space ${\rm Hom}_A(M,\,\Omega^1(M))$ via $\delta^1_{\nabla}.$

\begin{Cor}\label{C:ranknabla*}
If $\langle\,-\,,\,-\,\rangle$ is symmetric,  the dimension of  the  tangent space of $\mathcal{S}_{ym}$ at $\nabla,$ where $\nabla$ is a flat connection,  is  $m-r$, with $r$ the rank of the bilinear form
 $(\delta^1_{\nabla})^*\langle\,-\,,\,-\,\rangle.$ 
\end{Cor}

Let us assume that $k$ is ${\mathbb C}$ or ${\mathbb R}$ and let $q\in k^m$ be the point that corresponds to a Yang-Mills connection $\nabla$. \begin{Prop}\label{Prop:Isolated}
1) The point $q$ is an isolated point in ${\mathcal S}_{\rm ym}\subset k^m$ iff the Hessian matrix $\operatorname{Hess}_q(P)$ is nonsingular.

2) If $\nabla$ is a flat connection and $H^1({\rm Hom}(M,\,\Omega^{\bullet}(M)),\,\delta^{\bullet}_{\nabla})\ne 0$, then $q$ is not an isolated point in ${\mathcal S}_{ym}$.
\end{Prop}
{\it Proof.} 
For the second statement. By Proposition \ref{DeP:formation},    there exists a nontrivial  deformation of $\nabla$ by a family of flat connections; thus, it is a deformation in    ${\mathcal S}_{ym}.$ 
\qed
 
\smallskip

When $k={\mathbb R}$, if $M$ admits a connection $\nabla$ satisfying the hypotheses of the second statement of Proposition \ref{Prop:Isolated}, then the Yang-Mills functional is not a Morse map.

% Hessian matrix of $P$ is nonsingular at all the critical points of $P$, then the Yang-Mills functional is a Morse map and ${\mathcal S}_{\rm ym}$ is set of isolated points.

 \subsubsection{Case ${\rm dim}_k({\rm Hom}_A(M,\,\Omega^1(M) )=2$.}
 Along this subsection {\it we assume that $m=2$}. Fixed an affine frame $(\nabla;\,E_1,E_2)$ for ${\mathcal C}$, 
 the curvature of an arbitrary  connection $\Hat\nabla$ can be written in the form
 \begin{equation}\label{KHatdim2}
 K_{\Hat\nabla}=K_{\nabla}+xA_1+yA_2+x^2T_1+xyT  +y^2T_2,
 \end{equation}
 where $A_i:=\delta^1_{\nabla}(E_i)$, $T_i:=E^{1}_i\circ E_i$ for $i=1,2$; 
  $T:=E_1^{1}\circ E_2+E_2^{1}\circ E_1$ 
 and $x,\,y\in k.$ 
 Then 
 $\partial/{\partial x} ( K_{\Hat\nabla})= A_1+2xT_1+yT$, and the
 following polynomials $q(x,\,y)$ and $r(x,\,y)$ have degree $\leq3$.
 $$q(x,y)=\langle\frac{\partial K_{\Hat\nabla}}{\partial x}, K_{\Hat\nabla}\rangle+ \langle K_{\Hat\nabla},   \frac{\partial K_{\Hat\nabla}} {\partial x}\rangle,\;  r(x,y)=\langle\frac{\partial K_{\Hat\nabla}}{\partial y},  K_{\Hat\nabla}\rangle+ \langle K_{\Hat\nabla},   \frac{\partial K_{\Hat\nabla}} {\partial y}\rangle.$$  
% Thus, $q(x,\,y)=\sum_{i+j\leq 3}x^iy^jC_{ij}.$ 
%We set  
%  $r(x,\,y)$ for the polynomial obtained from $q(x,\,y)$ by exchanging $x\leftrightarrow y.$  
 By (\ref{Flat-YM.Eq}), $\Hat\nabla$ is Yang-Mills connection if 
%not flat, i.e., such that $P(x,\,y)\ne 0,$ then 
 $q(x,\,y)=0=r(x,\,y).$ That is, the set  of Yang-Mills connections on $M$ can be identified with the algebraic subset of ${\mathbb A}^2_k$  
 \begin{equation}\label{S_YM}
 \mathcal{S}_{ym}=\{(x,\,y)\in k^2\,|\, q(x,y)=0=r(x,\,y) \} 
 \end{equation}
 
%%%%%%%%%%%%%%%%%%%%%%%%%%%%%%%%%%%%%%%%%%%%%%%%%%%%%%%%%%%%%%%%%%%%%%%%%%%%%%%%%%%%%%%%%%%%%%%%%%%%%%%%%%%%%%%%%%%%%%%%%%%%%%%%%%%%%%%%%%%%%%%%%%%%

 \begin{Rems}\label{R:trivial}
 If $k$ is algebraically closed, then the number of points of $\mathcal{S}_{ym}$ which are on the ``horizontal'' line $y=\mu$ is  $\leq 3,$ obviously.
 \end{Rems}
 
 We will write the above polynomials $q$ and $r$ as elements of $k[y][x]$
 $$q=\sum_{a=0}^3u_a(y) x^{3-a},\quad r=\sum_{a=0}^3v_a(y) x^{3-a},$$
 with ${\rm deg}(u_a),\,{\rm deg}(v_a)\leq a.$
 
Fixed $y=\mu$, we denote by $q_{\mu}$ and $r_{\mu}$ the polynomials of $k[x]$
$p(x,\,\mu)$ and $\,r(x,\,\mu),$ respectively.
The polynomials  $q_{\mu}(x)$ and $r_{\mu}(x)$ have a common factor if the resultant 
 $R(\mu):={\rm Result}_x(q_{\mu},\,r_{\mu})=0.$
  Hence, the values of $\mu$ for which  the polynomial ${R}(\mu)$  vanishes are those   for which the the system of equations $q_{\mu}(x)=0,\;r_{\mu}(x)=0$    
   has solutions. Therefore, we have proved the following proposition.

\begin{Prop}\label{P:dimension2} 
Along the  horizontal line $y=\mu$ of $k^2,$
there exist
 points defining Yang-Mills connections iff $\mu$ is a root of the polynomial $R(\mu).$
% $\mathrm {Result}_x(q_{\mu},\, r_{\mu}).$
 \end{Prop}

Next we analyze in how many horizontal lines in $k^2$ there exist a Yang-Mills connection; that is, the possible roots of $R(\mu).$ 
%$\mathrm {Result}_x(q_{\mu},\, r_{\mu}).$
 This  resultant is the following  $6\times 6$ determinant \cite[p.\,155]{Cox} 
$${\rm Result}_x(q_{\mu},r_{\mu})=
\begin{vmatrix}
 u_0 & 0 &  0 & v_0 & 0 & 0 \\
 u_1 & u_0 &  0 &v_1& v_0 & 0 \\
u_2 & u_1  & u_0 & v_2 & v_1 & v_0 \\
u_3 &  u_2 & u_1  & v_3 & v_2 & v_1 \\
0  & u_3 & u_2 & 0 & v_3 & v_2  \\
0 & 0 & u_3 & 0 & 0 & v_3
\end{vmatrix}  $$
The nonzero terms in the expansion of this determinant are products of the form
$$u_{i_1}u_{i_2}u_{i_3}v_{i_4}v_{i_5}v_{i_6},\,\,\text {wtith}\;\; \sum_{a=1}^6 i_a=9.$$
Since  $u_a$ and $v_a$ are polynomials with degree $\leq a$, then the degree of the resultant is $\leq 9.$ 
 %Taking into account also the case $(\lambda=0, \mu=1),$ 
 From Proposition \ref{P:dimension2} together with Remark \ref{R:trivial}, it follows   the following proposition.
\begin{Prop}\label{Number_case_n=2}
%The number of elements
Assuming that $k$ is algebraically closed, if the polynomial ${\rm Result_x}(q_{\mu},r_{\mu})\not \equiv 0,$ then the cardinality of the set   Yang-Mills connections on $M$
%$$\{\text {nonflat Yang-Mills connections on}\, M\}$$
is $\leq 27.$
\end{Prop}
 
 When $R(\mu)\equiv 0,$ then the polynomials $q_{\mu}(x)$ and $r_{\mu}(x)$ have a common factor nontrivial in $k[\mu,\,x].$ That is, $g(x,\,\mu):={\rm gcd}_x(q_{\mu},\,r_{\mu})$ has degree $\geq 1.$ Then
 $${\mathcal S}_{ ym}=\{(x,\,\mu)\,|\, g(x,\,\mu)=0\}$$
 is an algebraic curve in ${\mathbb A}_k^2$ of degree $\leq 3.$

\subsubsection{
Regular Module of a $2$-dimensional Algebra.}\label{EX:k`2}

Let $A$ be a unital $2$-dimensional $k$-algebra, where $k$ is a  not necessarily algebraically closed field. Here we consider the Yang-Mills connections on the right regular module of $A$.

We fix a $k$-basis ${\mathcal B}=\{e_1,\,e_2=1_A\}$ of $A$, then the ring structure of $A$ is determined, by the pair $(\alpha,\,\beta)\in k^2$ defined by  
$e_1\cdot e_1= \alpha e_1 +\beta e_2.$ In fact, $A\cong k[t]/(t^2-\alpha t-\beta).$ The element $\alpha^2+4\beta$ is the discriminant of the polynomial $t^2-\alpha t-\beta.$ 
If $\{e'_1,\,e'_2=1_A\}$ is other basis of $A,$ then we write $e'_1\cdot e'_1=\alpha'e'_1+\beta'e'_2.$ It is easy to check that
$\alpha^2+4\beta=r^2(\alpha'^2+4\beta')$, with $0\ne r\in k.$

   We will prove the following theorem relative to space of Yang-Mills connections gauge non-equivalent on the regular right $A$-module.
   % $M:=A_A$.
  \begin{Thm}\label{Th_S_ym}
  The cardinality of the quotient space $\mathcal{S}_{ym}(A)/{\rm Aut}_A(A)$ is 
  % $1$ or $2$.
  $${\rm Card}\big(\mathcal{S}_{ym}(A)/{\rm Aut}_A(A)\big)=\begin{cases}
  2,\; \text{if}\,\; \alpha^2+4\beta\ne 0\\
  1,\; \text{if}\,\; \alpha^2+4\beta= 0.
  \end{cases}
  $$
  \end{Thm}
  
Previously, we determine an expression for the curvature of an arbitrary connection on $M:=A_A$.

A basis for the $k$-vector space $\Omega^1(M)=A\otimes \bar A,$ obtained from the above ${\mathcal B}$, is $\tilde{\mathcal B}=\{\epsilon_1:=e_1\otimes\bar e_1,\,\epsilon_2:=e_2\otimes\bar e_1\}$.
According to (\ref{dpsi}) the operator 
 $  {\rm d}:M=A\to\Omega^1(M)=\Omega^1A,$ is given by
${\rm d}e=1_A\otimes\bar e=e_2\otimes\bar e.$  Furthermore, $\operatorname{d}$ is a connection on $M.$ As ${\rm d}^2=0,$ this connection is flat.

In this case an element $E\in{\rm Hom}_A(M,\,\Omega^1(M))$
is determined  by the $1$-form $E(e_2),$ since $E(e_1)=E(1_Ae_1)=E(e_2)\cdot e_1.$ That is, $E$ can be identified with the $1$-form $E(e_2)\in \Omega^1A=A\otimes \bar A.$ So ${\rm Hom}_A(M,\,\Omega^1(M))
\cong\Omega^1A.$

We set $E_i$ for the 
morphism of ${\rm Hom}_A(A,\,\Omega^1A)$ such that $E_i(e_2)=\epsilon_i.$
Hence, $E_i(e_1)=E_i(e_2e_1)=E_i(e_2)\cdot e_1=(e_i\otimes \bar e_1)\cdot e_1.$
By (\ref{psipsi}) and taking into account that $\bar e_2=0,$
\begin{align}E_1(e_1)&=(e_1\otimes\bar e_1)\cdot e_1=-(e_1\cdot e_1)\otimes \bar e_1+e_1\otimes\overline{e_1\cdot e_1}\notag \\
 &=-(\alpha e_1+\beta e_2)\otimes\bar e_1+\alpha e_1\otimes\bar e_1=-\beta \epsilon_2. \notag
\end{align}
Analogously, $ E_2(e_1)=-\epsilon_1+\alpha \epsilon_2.$

Any connection on $M$ is of the form  $\nabla={\rm d}+xE_1+yE_2,$ where $x,y\in k$ and $E_i$  is considered as a map $A\to \Omega^1A.$
 %$E_1(e_2)=E_1,\quad E_2(e_1)=-E_1+\alpha E_2,\quad E_2(e_2)= E_2.$
Therefore, the matrix of the $k$-linear map $\nabla:A\to \Omega^1A$ with respect to the   bases ${\mathcal B}$ and $\tilde{\mathcal B}$ is 
\begin{equation}\label{Pmatrix1}
\begin{pmatrix} -y &  x \\ 1-\beta x+\alpha y & y\end{pmatrix}.
\end{equation} 
%The case $r=1=-s$ corresponds to the connection $\nabla={\rm d}.$ 

The curvature of $\nabla$
\begin{equation}\label{Curv-Regular}
K_{\nabla}=x\delta^1_{\rm d}E_1+y\delta^1_{\rm d}E_2+x^2E^1_1\circ E_1+ y^2E^1_2\circ E_2+xy( E^1_1\circ E_2+E^1_2\circ E_1  )
\end{equation}
$K_{\nabla}\in {\rm Hom}_A(M,\Omega^1 (M))\cong\Omega^2A$ is a morphism determined by the $2$-form $K_{\nabla}(e_2)$. Next, we will identify that $2$-form.

\smallskip

 By (\ref{Eî(m})   together with (\ref{psipsi}) and taking into account that $\overline{e_1\cdot e_1}=\alpha \bar e_1,$ it follows
\begin{align}(E^1_1\circ E_1)(e_2)&=E^1_1(\epsilon_1)=\epsilon_1\cdot\epsilon_1=(e_1\otimes\bar e_1)\cdot (e_1\otimes\bar e_1)= e_1\otimes\overline{e_1\cdot e_1}\otimes\bar e_1 \notag \\
&-(\alpha E_1+\beta e_2)\otimes(\bar e_1)^{\otimes 2}=-\beta e_2\otimes(\bar e_1)^{\otimes 2}  \notag 
\end{align}
It is immediate to check the following equalities
$$(E^1_2\circ E_2)(e_2)=e_2\otimes(\bar e_1)^{\otimes 2},\quad 
(E^1_1\circ E^1_2+E^1_2\circ E_1)(e_2)=\alpha e_2\otimes(\bar e_1)^{\otimes 2}$$

As ${\rm d}e_2=0,$ then 
$$(\delta^1_{\rm d}E_1)(e_2)=({\rm d}\circ E_1+E'_1\circ{\rm  d})(e_2)=
{\rm d}\epsilon_1={\rm d}(e_1\otimes \bar e_1)=e_2\otimes (\bar e_1)^{\otimes 2}.$$

 Since ${\rm d}\epsilon_2=0,$ $(\delta^1_{\rm d}E_2)(e_2)=0.$ 
Therefore, from (\ref{Curv-Regular}) it follows    the following proposition.
\begin{Prop}\label{P:Curvature_Example}
The curvature of the connection $\nabla={\rm d}+xE_1+yE_2$ is
$K_{\nabla}=(-\beta x^2+\alpha xy +y^2+x)\, e_2\otimes(\bar e_1)^{\otimes 2}$.
\end{Prop}

\begin{Rems}\label{asymptotes}
The curvature of $\nabla$ is determined by the constant $\kappa=-\beta x^2+\alpha xy +y^2+x\in k.$ The connection $\nabla'=d+rE_1+sE_2$ has the same curvature as $\nabla$ iff the point $(r,\,s)\in k^2$ belongs to the conic 
\begin{equation}\label{conic-kappa}
-\beta x^2+\alpha xy +y^2+x-\kappa=0.
\end{equation} 
  
\end{Rems}

\smallskip

The group ${\rm Aut}_A(M)$ consists of the maps $F_g:A\to A$ defined by the units $g\in A,$ with $F_g(e)=e\cdot g$. 
 %  $g=ae_1+be_2+ce_3$ such that $ac\ne 0.$ 
   The action of $F_g$ on   $\nabla$ is the connection $F_g\cdot \nabla$  defined by (\ref{gcdotvarphi})
  $$(F_g\cdot \nabla)(e)=(F_g\otimes{\rm id})(\nabla(e\cdot g^{-1})).$$

%\smallskip
\begin{Prop}\label{P:orbits}
1.) The orbit under the gauge group   of the connection ${\rm d}$ in the space of connections on $A_A$ is  the algebraic variety of ${\mathbb A}^2_k$ defined by   $-\beta x^2+\alpha xy+y^2+x=0.$

 2.) A connection is in the orbit of ${\rm d}$ iff its curvature vanishes.
\end{Prop}
{\it Proof.}
 For the first statement. Given $g=ae_1+be_2\in  A^{\times},$ then $g^{-1}=re_1+se_2$ where
 $r=-a/\Delta,$\, $s=(a\alpha+b)/\Delta,$ with $\Delta=ab\alpha+b^2-a^2\beta\ne 0.$

Now we consider the connection $F_g\cdot {\rm d}$ defined according to (\ref{gcdotvarphi}). Taking into account that
$${\rm d}(e_1\cdot g^{-1})={\rm d}(e_1\cdot(re_1+se_2))=d(r(\alpha e_1+\beta e_2)+se_1)=(r\alpha+s)\epsilon_2,$$
%,\quad {\rm d}(e_2\cdot g^{-1})=r\epsilon_2,$$
then 
$$(F_g\cdot {\rm d})(e_1)=(r\alpha+s)g\otimes \bar e_1=(r\alpha+s)
(a\epsilon_1+b\epsilon_2)=\Delta^{-1}(ab\epsilon_1+b^2\epsilon_2).$$
Analogously
 and analogously $(F_g\cdot d)(e_2)=\Delta^{-1}(-a^2\epsilon_1-ab\epsilon_2).$  Thus,
 the matrix of the the connection $F_g\cdot {\rm d}$  relative to the bases ${\mathcal B}$ and $\tilde{\mathcal B}$ is 
\begin{equation}\label{matrix=matrix}
(1/\Delta)\begin{pmatrix}ab & -a^2 \\
b^2 & -ab\end{pmatrix}
\end{equation}

Comparing (\ref{matrix=matrix}) with (\ref{Pmatrix1}) one obtains  the ``coordinates'' $x',\,y'$ of the connection $F_g\cdot {\rm d}.$ So $x'=-a^2/\Delta,$ $y'=-ab/\Delta.$ 
% Substituting these values and
 %Taking into account that
  Multiplying the equality  $\Delta=ab\alpha +b^2-a^2\beta,$ by  $x'/\Delta,$ it turns out that 
$\beta x'^2-\alpha x'y'-y'^2-x'=0.$
 That is, $(x',\,y')$ belongs to 
 the algebraic subset described in the first statement of the proposition.

\smallskip

Next consider the  second statement of the proposition. Obviously, if $\nabla$ is gauge equivalent to ${\rm d},$ then $\nabla$ is flat. 
Conversely, let us assume that $\nabla =d+xE_1+yE_2$  is flat. We need to find an element $g=ae_1+be_2\in A^{\times}$ such that the matrix (\ref{matrix=matrix}) be equal to (\ref{Pmatrix1}). From this equality, we deduce   the following condition which $a$ and $b$ must satisfy $xb=ya$.

We distinguish two cases  $x\ne 0$ and when $x=0.$ In the first case, we take $a=1$ and $b=yx^{-1}.$ With this choice, 
$\Delta=(xy\alpha +y^2-x^2\beta)x^{-2}.$ Since $K_{\nabla}=0$, from Proposition \ref{P:Curvature_Example}, we deduce $\Delta=-x^{-1}.$
Moreover, again by the vanishing of $K_{\nabla}$ 
$$\Delta^{-1}b^2 =-xb^2=-y^2x^{-1}=(x-\beta x^2+\alpha xy)x^{-1}=1-\beta x+\alpha y.$$
One has also $-\Delta^{-1}a^2=x$ and $-\Delta^{-1}ab=y.$
That is, the matrices   (\ref{matrix=matrix}) and  (\ref{Pmatrix1}) are equal. In other words,  
 the connection $\nabla$ is equal to $F_g\cdot {\rm d}$ when
$g=e_1+yx^{-1}e_2.$

When    $x=0$ the vanishing of $K_{\nabla}$ implies $y=0.$ So, in this case, we can take $a=0$ and $b$ an arbitrary element of $k^{\times}.$  
\qed

 \smallskip
 
 Since the discriminant of the conic $-\beta x^2+\alpha xy+ y^2 +x=0$ is $\alpha^2+4\beta,$ from the above proof it follows   the following corollary.
\begin{Cor}
If $k={\mathbb R}$, then the orbit of ${\rm d}$  is a hyperbola, a parabola, or an ellipse according as $\alpha^2+4\beta$ is positive, zero, or negative.
\end{Cor}  

The following three examples correspond to the cases enumerated en the corollary.
\begin{enumerate}
\item $A={\mathbb R}\times {\mathbb R}$. Here $1_A=(1,\,1)$, taking $e_1=(1,\,0)$, then $\alpha=1,\beta=0. $ So $\alpha^2+4\beta>0.$
\item $A={\mathbb R}[t]/(t^2).$ In this case for $e_1=t,$ $\alpha=0=\beta.$
\item $A={\mathbb C}.$ We take $e_1=i,$ then $\alpha^2+4\beta<0$.
\end{enumerate}

\smallskip

{\bf Proof of Theorem \ref{Th_S_ym}.} Given a connection on $M=A_A$, $\nabla={\rm d}+xE_1+yE_2$,  from  Proposition \ref{P:Curvature_Example} it follows
$$\langle K_{\nabla},\,K_{\nabla}\rangle=(x-x^2\beta+xy\alpha+y^2)^2{\rm const}.$$
By (\ref{partialQri}), the connection $\nabla$ is Yang-Mills
if 
$$(x-x^2\beta+xy\alpha+y^2)(1-2x\beta+y\alpha)=0= (x-x^2\beta+xy\alpha+y^2)(\alpha x+2y).    $$
Hence, ${\mathcal S}_{\rm ym}$ is the algebraic set $V(fg_1,\,fg_2)=V(f)\cup V(g_1,\,g_2),$ where $f=x-x^2\beta+xy\alpha+y^2$, $g_1=1-2x\beta+y\alpha$
and $g_2=\alpha x+2y.$  
Thus, it is necessary to distinguish two cases:
\begin{enumerate}
\item If $\alpha^2+4\beta\ne 0,$ then 
$${\mathcal S}_{ym}=\{(x,\,y)\in k\times k\,|\, x-\beta x^2+\alpha xy+y^2=0   \}\cup \{(x_0,\,y_0)\},$$
 with $(x_0,\,y_0)=(2,\,-\alpha)(\alpha^2+4\beta)^{-1}.$
 That is, ${\mathcal S}_{\rm ym}$ consists of the points of a conic together with its center.
 \item When $\alpha^2+4\beta = 0,$ 
 $${\mathcal S}_{ym}=\{(x,\,y)\in k\times k\,|\, x-x^2\beta+xy\alpha+y^2=0   \}$$
\end{enumerate}

In the first case, by Proposition \ref{P:orbits} the set 
${\mathcal S}_{ym}/{\rm Aut}_A(A)$ has only  two points: the class of the connection ${\rm d}$ and the class of ${\rm d}+x_0E_1+y_0E_2.$

In the second case, ${\mathcal S}_{ym}/{\rm Aut}_A(A)$ is the singleton consisting of the gauge class of ${\rm d}.$ \qed

\subsection{Yang-Mills Equation.} In this subsection we assume $k={\mathbb C}.$ 
Let us suppose that $\langle\,-\,,\,-\,\rangle$ is a {\it a positive definite Hermitian   form} on the complex vector space 
$$V:=  {\rm Hom}_A(M,\,\Omega^2(M)).$$ 

A ``variation'' of the connection $\nabla$ is of the form $\Hat\nabla=\nabla+tE$ with
$E\in W:={\rm Hom}_A(M,\,\Omega^1(M)).$ Then by (\ref{tildeK}) 
$$\frac{d}{dt}\langle K_{\Hat \nabla},\, K_{\Hat \nabla}\rangle\big|_{t=0}=2 {\rm Re}\langle K_{\nabla},\,\delta^1_{\nabla}(E)\rangle.$$
Hence, $\nabla$ is a Yang-Mills connection iff
$ {\rm Re}\langle K_{\nabla},\,\delta^1_{\nabla}(E)\rangle=0$ for all $E\in W$.

We set  $W:={\rm Hom}_A(M,\,\Omega^1(M))$ and assume that
 the real vector space $W_{\mathbb R}$ is endowed with   an inner product, $(\,.\, ,\,.\,)$. On the other hand,  the real vector space $V_{\mathbb R}$ is equipped with the inner product  $ \langle\,-\,,-\,\rangle_{\mathbb R}={\rm Re}  \langle\,-\,,-\,\rangle$. Hence,
 the Yang-Mills equation may be written
\begin{equation}\label{YM-EQ-Herm}
\delta^{\dagger}_{\nabla} K_{\nabla}=0,
\end{equation}
where $\delta^{\dagger}_{\nabla}:V_{\mathbb R}\to W_{\mathbb R}$ is the adjoint of $\delta^{1}_{\nabla}.$ 

In the context of differential geometry, the Yang-Mills connections are those whose curvature is harmonic with respect to the self connection. The translation of this condition to our setting is the Bianchi identity (Proposition \ref{Prop:Bianchi}) together with (\ref{YM-EQ-Herm}).

\smallskip 
 
We will assume that the inner  product $\langle -,\,-\,\rangle$  is
 invariant under the action of the gauge group ${\rm Aut}_A(M)$, in the sense that
 $$\langle (F\otimes{\rm id})\circ v\circ F^{-1},\,  (F\otimes{\rm id})\circ \tilde v\circ F^{-1}\rangle=\langle v,\,\tilde v\rangle$$
 for all $F\in{\rm Aut}_A(M)$ an $v,\tilde v\in V.$
 
 Then, by (\ref{g.curvature}), the Yang-Mills functional is also invariant under action of ${\rm Aut}_A(M);$ that is, ${\sf YM}(\nabla)={\sf YM}(F\cdot \nabla).$ Thus, ${\sf YM}$ can be considered as a functional defined on the topological quotient 
 $$\{\text{connections on}\,M\}/{\rm Aut}_A(M).$$
 
 %%%%%%%%%%%%%%%%%%%%%%%%%%%%%%%%%%%%%%%%%%%%%%%%%%%%%%%%%%%%%%%%%%%%%%%%%%%%%%%%%%%%%%%%%%%%%%%%%%%%%%%%%%%%%%%%%%%%%%%%%%%%%%%%%%%%%%%%%%%%%%%%%%%%%%%%%%%%%%%%%%

 %%%%%%%%%%%%%%%%%%%%%%%%%%%%%%%%%%%%%%%%%%%%%%%%%%%%%%%%%%%%%%%%%%%%%%%%%%%%%%%%%%%%%%%%%%%%%%%%%%%%%%%%%%%%%%%%%%%%%%%%%%%%%%%%%%%%%%%%%%%%%%
 
  \subsubsection{ Yang-Mills Deformations of a Flat Connection}
 Let us consider an infinitesimal deformation of the {\it flat} connection $\nabla,$ consisting of Yang-Mills connections. As in Section \ref{Ss:Flat}, we set
 $\nabla_{\epsilon}=\nabla+\epsilon E,$ and  according to (\ref{YM-EQ-Herm})  
 \begin{equation}\label{Auxdelta}
 \delta^{\dagger}_{\nabla_{\epsilon}}K_{\nabla_{\epsilon}}=0,\; \text{for all}\;\epsilon.
 \end{equation}
  By (\ref{deltaknabla}), for any $F\in{\rm Hom}_A(M,\,\Omega^1(M)),$  
 $$\delta^1_{\nabla_{\epsilon}}(F)=(\nabla^{(1)}+\epsilon E^1)\circ F+F^1\circ(\nabla+\epsilon E); $$ that is, $\delta^1_{\nabla{\epsilon}}=\delta^1_{\nabla}+\epsilon\tau$, with $\tau(F)=E^1\circ F+F^1\circ E.$
 
 From (\ref{tildeK}), it follows $K_{\nabla_{\epsilon}}=\epsilon\delta^1_{\nabla}(E)+\epsilon ^2E^1\circ E.$ 
 Hence,
 $$\delta^{\dagger}_{\nabla_{\epsilon}}(K_{\epsilon})=( \delta^{\dagger}_{\nabla}+\epsilon\tau^{\dagger} )(\epsilon\delta^1_{\nabla}(E))+O(\epsilon^2).$$
 % $$\delta^{\dagger}_{\nabla_{\epsilon}}(K_{\epsilon})=\epsilon\delta^{\dagger}\delta^1_{\nabla}(E)+O(\epsilon^2).$$
 From (\ref{Auxdelta}), it follows $\delta^{\dagger}_{\nabla}\delta^1_{\nabla}(E)=0.$ That is, $0=\langle\delta^1_{\nabla}(E),\,\delta^1_{\nabla}(E)\rangle_{\mathbb R}.$ Thus, $\delta^1_{\nabla}(E)=0$; in other words, $E$ is a $1$-cocycle in the complex (\ref{complex-delta}).
 %$({\rm Hom}_A(M,\,\Omega^{\bullet}(M),\,\delta_{\nabla}^{\bullet}).$ 
 We have the following proposition.
 
 \begin{Prop}\label{P:Deformation2}
Let $\nabla$ be a flat connection on $M,$ the space of infinitesimal Yang-Mills deformations of $\nabla,$ modulo gauge transformations,  is the  first cohomology group
$H^1(\Omega^{\bullet}({\rm End}_A(M))).$
\end{Prop}
 
 %%%%%%%%%%%%%%%%%%%%%%%%%%%%%%%%%%%%%%%%%%%%%%%%%%%%%%%%%%%%%%%%%%%%%%%%%%%%%%%%%%%%%%%%%%%%%%%%%%%%%%%%%%%%%%%%%%%%%%%%%%%%%%%%%%%%%%%%%%%%%%%%%%%%%%%%%%%%%%%%%%%%%%%%%%%%%%%%%%%%%%%%%%%%%%%%%%%%%%%%%%%%%%%%%%%%%%%%%%%%%

 \smallskip

\smallskip
\subsection{Yang-Mills on $D^b(\mathbf{mod}_A)$}
Let 
$(P_{\bullet},\,\partial_{\bullet})$ be  a bounded complex of projective right $A$-modules. We assume that on each $A$-module $H_i(P_{\bullet})$ is defined  a $k$-valuated bilinear nondegenee form $\langle -\,,\,-\rangle_i.$
 
Given a connection $\varphi_{\bullet}$ on the object $P_{\bullet}\in D^b(\mathbf{mod}_A),$ it determines a connection $\nabla_i$ on the homology $H_i(P_{\bullet}),$ as we said in Section \ref{C-Derived-Cat}. One defines the Yang-Mills functional on $\varphi_{\bullet}$ by
\begin{equation}\label{Y-M-derived}
{\sf YM}(\varphi_{\bullet})=\sum_i(-1)^i\langle K_{\nabla_i},\,K_{\nabla_i}\rangle_i.
\end{equation}
 A connection on $P_{\bullet}$ that makes  stationary the functional (\ref{Y-M-derived}) is  called a Yang-Mills connection.

According to Proposition \ref{P:Atiyah3}, a ``variation'' of $\varphi_{\bullet}$ is given by an element $\xi$ of the space  ${\rm Hom}_{D^b(\mathbf{mod}_A)}(P_{\bullet},\,\Omega^1(P_{\bullet} )).$ 
Thus, $\xi$ 
gives rise to maps $\Hat\xi_i:H_i(P_{\bullet})\to \Omega^1(H_i(P_{\bullet}));$ that is, to variations for the connections $\nabla_i$ on the homology modules $H_i(P_{\bullet}).$ Furthermore, by Proposition \ref{P:K_Hat_Delta} the curvature  
$$K_{{\nabla_i}+\epsilon\Hat\xi_i}=K_{\nabla_i}+\epsilon\delta^1_{\nabla_i}(\Hat\xi_i)+\dots.$$ Hence, by  (\ref{EqYMGeneral})
$$\frac{d}{d\epsilon}{\sf YM}\big(\varphi_{\bullet}+\epsilon\xi\big)\bigg|_{\epsilon=0}=\sum_i(-1)^i\big(\langle K_{\nabla_i},\,\nabla_i(\Hat\xi_i)\rangle_i + 
\langle  \nabla_i(\Hat\xi_i),\, K_{\nabla_i}\rangle_i \big).$$
Hence, $\varphi_{\bullet}$ is a Yang-Mills connection iff 
\begin{equation}\label{Y-Min D^b}
0=\sum_i(-1)^i(\langle K_{\nabla_i},\, \delta^1_{\nabla_i}(\Hat\xi_i)\rangle_i + 
\langle   \delta^1_{\nabla_i}(\Hat\xi_i),\, K_{\nabla_i}\rangle_i )
\end{equation}
for all  $\xi\in {\rm Hom}_{D^b(\mathbf{mod}_A)}(P_{\bullet},\,\Omega^1(P_{\bullet} )).$ 
Therefore, one has the following proposition.
\begin{Prop}\label{P:Y-MY-M} 
If for all $i$ the connection $\nabla_i$ is Yang-Mills on $H_i(P_{\bullet})$, then $\varphi_{\bullet}$ is a Yang-Mills connection on $P_{\bullet}\in D^b(\mathbf{mod}_A).$ 
\end{Prop}
 The next proposition provides a partial converse to the preceding one.
\begin{Prop}\label{P:Y-MY-M(1)}
Let   us assume that $A$ is right semisimple ring. If $\varphi_{\bullet}$ is a Yang-Mills connection on $P_{\bullet},$ then $\nabla_i$ is a Yang-Mills connection  on $H_i(P_{\bullet}).$ 
\end{Prop}
{\it Proof.} Given a ``variation'' 
$\chi\in{\rm Hom}_A(H_i(P_{\bullet}),\,\Omega^1(H_i(P_{\bullet})),$ we need to show that $\langle K_{{\nabla}_i},\,\delta^1_{\nabla_i}(\chi) \rangle_i
+\langle \delta^1_{\nabla_i}(\chi),\,K_{{\nabla}_i}\rangle_i=0.$
 
  Since $A$ is semisimple the following two exact sequences split
$$0\to {\rm Ker}(\partial_i)\to P_i\to {\rm Coim}(\partial_i)\to 0$$
$$0\to {\rm Im}(\partial_{i-1})\to {\rm Ker}(\partial_i)\to H_i(P_{\bullet}) \to 0.$$
Then $P_i\cong H_i(P_{\bullet})\oplus G_i,$ with $G_i={\rm Coim}(\partial_i)\oplus {\rm Im}(\partial_{i-1}).$ With these identifications the operator $\partial_i:P_i\to P_{i-1}$ reads
\begin{equation}\label{partialH+G}
\partial_i: H_i(P_{\bullet})\oplus G_i\to H_{i-1}(P_{\bullet})\oplus G_{i-1},\quad (x,\,y)\mapsto (0,\,\partial_iy).
\end{equation} 
The variation $\chi$ can be extended to a morphism for
$$\xi_r:H_r\oplus G_r\to \Omega^1(H_r)\oplus\Omega^1( G_r)$$
$$\xi_r(a,\,b)=\begin{cases}(\chi(a),\,0),\; \text{if}\; r=i\\
(0,\,0),\; \text{if}\; r\ne i.
\end{cases}
$$
It is immediate to check the compatibility of the morphisms $\xi_r$ with the boundary operators (\ref{partialH+G}). Thus, we have defined an element $\xi_{\bullet}\in{\rm Hom}_{D^b(\mathbf{mod}_A)}(P_{\bullet},\,\Omega^1(P_{\bullet})).$ With the notations used previously 
$\Hat\xi_{i}=\chi$ and $\Hat\xi_r=0$ for $r\ne i.$  As $\varphi_{\bullet}$ is Yang-Mills, from (\ref{Y-Min D^b}), it follows 
$\langle K_{\nabla_i},\,\delta^1_{\nabla_i}(\chi)\rangle + \langle \delta^1_{\nabla_i}(\chi),\,  K_{\nabla_i}\rangle=0.$ \qed


\smallskip



\begin{thebibliography}{99}




\bibitem{Cohn}
Cohn, P.M.: {\it Basic Algebra: Groups, Rings and Fields}. Springer-Verlag 2003.

\bibitem{Cox}  
  Cox, D., Little, J. and O'Shea, D.:{\it Ideals, Varieties and Algorithms.} Springer 2007.
  
 \bibitem{C-Q}
Cuntz, J. and Quillen, D.: {\em Algebra Extensions and Nonsingularity.}
 J. Amer. Math. Soc. {\bf 8} (1995) 251--289.  
  
\bibitem{Deligne}
 Deligne, P.: {\it Equations Diff\'erentialles \`a Points Singuliers R\'eguliers.} Lecture Notes {\bf 163}. Springer-Verlag, Berlin 1970.



\bibitem{Eisenbud}
 Eisenbud, D.: {\em Commutative Algebra with a View toward Algebraic
Geometry}. Springer-Verlag 1995.




\bibitem{Ginzburg}
 Ginzburg, V.: {\it Lectures on Noncommutative Geometry}, 2005. {\tt arXiv:0506603 [math. AG]}.



\bibitem{G-H}
 Griffiths, P. and  Harris, J.: {\it Principles of Algebraic Geometry}.
 John Wiley, New York 1994.



\bibitem{Karoubi}
Karoubi, M.: {\it Homology Cyclique et K-Theory.} Astérisque {\bf 149}
Societé Mathématique de France 1987.


\bibitem{Loday}
 Loday, J.-L.:{\it Cyclic Homology.} Springer-Verlag, Berlin 1998



\bibitem{Stacks}
The Stacks Project
https://stacks.math.columbia.edu

 


\bibitem{Vina24}
Vi\~na, A.: {\it Holomorphic Gauge Fields on $B$-Branes}. Geom. Integr.  Quantization {\bf 28}  (2024) 81--92. 
 
\bibitem{Vina24b}
Vi\~na, A.: {\it Holomorphic Yang-Mills Fields on $B$-Branes}. J. Geom. Symmetry Phys.  {\bf 70}  (2024) 73--104. 



\end{thebibliography}
\end{document}